\documentclass[10pt,a4paper]{amsart}
\usepackage[margin=22mm]{geometry}
\usepackage[T1]{fontenc}
\usepackage{lmodern,amssymb,mathtools}
\usepackage[expansion=false]{microtype}
\usepackage[hidelinks]{hyperref}
\hypersetup{
  bookmarksdepth=3,
  pdftitle={A proof of Hązła’s conjecture on same-set hitting},
  pdfauthor={Simone Costa},
  pdfsubject={Same-set hitting in finite product spaces},
  pdfkeywords={Same-set hitting, arithmetic progressions, binary differences}
}
\allowdisplaybreaks[2]
\newcommand{\Exp}{\mathbb E}
\newcommand{\prb}{\mathbb P}
\newcommand{\RR}{\mathbb R}
\newcommand{\CC}{\mathbb C}
\newcommand{\ZZ}{\mathbb Z}
\newcommand{\FF}{\mathbb F}
\newcommand{\Cov}{\operatorname{Cov}}
\newcommand{\sppt}{\operatorname{supp}}
\newcommand{\ind}{\mathbf 1}
\newcommand{\ab}{\operatorname{ab}}
\newcommand{\Haz}{H\k{a}z{\l}a}
\newcommand{\PP}{\mathcal P}
\newcommand{\eps}{\varepsilon}
\newcommand{\del}{\Delta_\pi}
\newtheorem{theorem}{Theorem}[section]
\newtheorem{proposition}[theorem]{Proposition}
\newtheorem{lemma}[theorem]{Lemma}
\newtheorem{corollary}[theorem]{Corollary}
\begin{document}
\title[Same-set hitting in finite correlated spaces]{A proof of H\k{a}z{\l}a's conjecture on same-set hitting}
\author{Simone Costa}
\address{DICATAM, Universit\`a degli Studi di Brescia, Via Branze 43,
  25123 Brescia, Italy}
\email{simone.costa@unibs.it}
\date{}
\begin{abstract}
Let \(\Omega\) be finite and let \(\mu\) be a law on \(\Omega^k\)
with common marginal \(\pi\), where \(k\ge2\).
Suppose that \(\mu(x,\ldots,x)>0\) for every \(x\in\sppt\pi\).
Let \(X_1,\ldots,X_k\) be the rows of an array of \(n\) independent
columns of law \(\mu\). We prove that for every \(\alpha\in(0,1]\)
there exists \(c=c(\mu,\alpha)>0\) such that
\[
 \pi^{\otimes n}(A)\ge\alpha\quad\Longrightarrow\quad
 \prb(X_1\in A,\ldots,X_k\in A)\ge c
 \qquad(n\ge1,\ A\subseteq\Omega^n).
\]
This proves \Haz{}'s conjecture and extends it to arbitrary common marginals.

One consequence concerns affine lines with restricted directions over finite fields.
Let \(q\) be a prime power and \(0\in S\subseteq\FF_q\)
with \(|S|\ge2\). For all sufficiently large \(n\), every subset of
\(\FF_q^n\) of density at least \(\alpha>0\) contains
\(\gg_{q,|S|,\alpha}(q|S|)^n\) distinct affine lines with a direction
vector in \(S^n\setminus\{0\}\).
For \(S=\{0,1\}\), this extends Shahab's bound for
Green's Problem~17(ii) from \(\FF_3\) to every finite field.

Moreover, for centred Gaussian columns with transitive permutation
symmetry{}, we give a necessary and sufficient condition on the
covariance matrix for the probability bound above to hold.
\end{abstract}
\maketitle

\section{Introduction}

If \(k\) independent random words have the same distribution, the
probability that they all belong to a set of measure \(\alpha\) is
\(\alpha^k\). We now allow dependence within each column,
keeping the columns independent and identically distributed.
For each \(\alpha>0\), when does this probability admit a positive
lower bound uniform in the word length and in the choice of a set
of measure at least \(\alpha\)?

A necessary condition is that each letter in the marginal support
can occur simultaneously in all \(k\) positions.
\Haz{}, Holenstein and Mossel~\cite[\S1.5.2]{HHM} asked whether this
condition is sufficient for \(k\ge3\).
\Haz{}~\cite[Conjecture~4]{Hazla} conjectured that it is when the
marginals are uniform.

Let \(\Omega\) be finite, \(k\ge2\), and \(\mu\) a law on \(\Omega^k\)
with common marginal \(\pi\). Write \([m]=\{1,\ldots,m\}\) for
each positive integer \(m\), and \(\ind_B\) for the indicator of a
set \(B\). For \(n\ge1\) let
\[
  (X_{1,i},\ldots,X_{k,i})_{i=1}^n\sim\mu^{\otimes n},
  \qquad X_r=(X_{r,1},\ldots,X_{r,n})\quad(r\in[k]).
\]
We use the set formulation of \Haz{}, Holenstein and
Mossel~\cite[Definition~1.1 and the observation following it]{HHM}.
We call \(\mu\) \emph{same-set hitting} if, for every \(\alpha\in(0,1]\),
\begin{equation}\label{hit}
 c(\mu,\alpha):=
 \inf_{n\ge1}\ \inf_{\substack{A\subseteq\Omega^n\\
                   \pi^{\otimes n}(A)\ge\alpha}}
 \prb(X_1\in A,\ldots,X_k\in A)>0.
\end{equation}

If \(\mu\) is same-set hitting and \(x\in\sppt\pi\), taking \(n=1\),
\(A=\{x\}\) and \(\alpha=\pi(x)\) in~\eqref{hit} gives
\[
             \mu(x,\ldots,x)\ge c(\mu,\pi(x))>0.
\]
Our main result shows that this necessary condition is also sufficient.

\begin{theorem}\label{main}
Let \(\Omega\) be finite, \(k\ge2\), and \(\mu\) a law on
\(\Omega^k\) with common marginal \(\pi\).
Then \(\mu\) is same-set hitting if and only if
\begin{equation}\label{positive}
 \mu(x,\ldots,x)>0\qquad (x\in\sppt\pi).
\end{equation}
\end{theorem}

\Haz{}, Holenstein and Mossel~\cite[Theorems~1.5 and~1.6]{HHM}
proved the result for \(k=2\) and, for arbitrary \(k\), under the
additional assumption that every event determined almost surely both by one entry of
a column and by the remaining entries has probability zero or one.
For \(k=3\), Bhangale, Khot, Liu and Minzer~\cite[Theorem~1.4]{Three}
proved the bound for all sufficiently large \(n\) under~\eqref{positive}
and the additional assumption that the only maps
\(\sigma_r:\sppt\pi\to\ZZ\) satisfying
\[
 \sigma_1(x_1)+\sigma_2(x_2)+\sigma_3(x_3)=0
 \qquad((x_1,x_2,x_3)\in\sppt\mu)
\]
are constant. An earlier version of this paper
(\href{https://arxiv.org/abs/2612.39308v2}{arXiv:2612.39308v2})
established the case \(k=3\) without this additional assumption.

We also extend Theorem~\ref{main} to independent columns with different laws,
assuming a uniform positive lower bound on the diagonal masses over
their respective marginal supports (Corollary~\ref{varying}).
The next two corollaries concern arithmetic progressions
and affine lines. We prove both at the end of Section~\ref{sec:final}.

For fixed \(m\ge3\), the density Hales--Jewett theorem guarantees that
every subset of \((\ZZ/m\ZZ)^n\) of fixed positive density contains
a nontrivial \(m\)-term arithmetic progression with common difference
in \(\{0,1\}^n\), provided \(n\) is sufficiently large.
A natural question is whether such a set contains a positive proportion
of all these progressions~\cite{Hazla}. Even over prime fields of odd
order, the usual averaging argument over affine subspaces does not apply
directly, since affine embeddings need not preserve binary
differences~\cite{Three}.

For \(m=3\), this is Green's Problem~17(ii)~\cite{Green}.
Shahab~\cite{Shahab} proved that, for all sufficiently large \(n\),
every subset of \(\FF_3^n\) of density at least \(\alpha>0\) contains
\(\gg_\alpha 6^n\) progressions \(x,x+d,x+2d\) with
\(d\in\{0,1\}^n\setminus\{0\}\). We extend this bound to cyclic groups
of arbitrary order by applying Theorem~\ref{main} to finite groups.

Let \(G\) be a finite group and let \(Y\) be uniform on \(G^n\).
Independently of \(Y\), take \(D=(D_1,\ldots,D_n)\) with independent
Bernoulli entries of parameter \(t\).
For \(g\in G\) and \(d\in\{0,1\}^n\) write \(g^dY=(g^{d_i}Y_i)_{i=1}^n\).

\begin{corollary}\label{count}
For \(0<t<1\) and \(0<\alpha\le1\), there exists \(b(G,t,\alpha)>0\)
such that for every \(n\ge1\) and \(A\subseteq G^n\),
\[
 |A|\ge\alpha |G|^n
 \quad\Longrightarrow\quad
 \prb(g^DY\in A\ \text{for all }g\in G)\ge b(G,t,\alpha).
\]
In particular, for each integer \(m\ge2\) and all sufficiently large \(n\),
every \(A\subseteq(\ZZ/m\ZZ)^n\) with \(|A|\ge\alpha m^n\) satisfies
\[
 \#\{(x,d)\in(\ZZ/m\ZZ)^n\times(\{0,1\}^n\setminus\{0\}):
         x+jd\in A\ \text{for all }0\le j<m\}\gg_{m,\alpha}(2m)^n .
\]
\end{corollary}

For \(m\ge3\) and \(A\subseteq(\ZZ/m\ZZ)^n\) invariant under
coordinate permutations, the second part of Corollary~\ref{count}
follows from the count after~\cite[Theorem~2]{Hazla} by omitting
the \(|A|\) pairs with \(d=0\).

For \(G=(\FF_q,+)\), the points \(Y+aD\), \(a\in\FF_q\), in
Corollary~\ref{count} form an affine line with a binary direction vector
whenever \(D\ne0\). By rescaling the coordinates independently, we obtain
the following extension.
For \(x,d\in\FF_q^n\), write
\(x+\FF_qd=\{x+ad:a\in\FF_q\}\).

\begin{corollary}\label{field}
Let \(q\) be a prime power, \(0\in S\subseteq\FF_q\), \(|S|\ge2\)
and \(0<\alpha\le1\). There are \(c_0=c_0(q,|S|,\alpha)>0\) and
\(n_0=n_0(q,|S|,\alpha)\ge1\) such that for every \(n\ge n_0\) and
\(A\subseteq\FF_q^n\) with \(|A|\ge\alpha q^n\),
\[
 \#\{(x,d)\in\FF_q^n\times(S^n\setminus\{0\}):
                         x+\FF_qd\subseteq A\}
 \ge c_0(q|S|)^n .
\]
\end{corollary}

Each pair \((x,d)\) counted in Corollary~\ref{field} determines the
ordered pair \((x,x+d)\) of distinct points on the line. Thus each
line is counted at most \(q(q-1)\) times, and the same asymptotic
lower bound holds for the number of distinct lines.

A further application of Theorem~\ref{main} concerns Gaussian columns.
Using the multivariate central limit theorem, we transfer the probability
bound from finite to Gaussian distributions with the corresponding
covariance matrix (Corollary~\ref{transfer}).
For centred Gaussian columns with transitive permutation symmetry, we
obtain a necessary and sufficient condition for same-set hitting
(Theorem~\ref{transitive}). As a consequence,
we recover Manuja's bound~\cite{Manuja} for the Gaussian conjecture of
Bhangale, Khot, Liu and Minzer~\cite{Three}.

\smallskip\noindent\textit{Outline of the proof of Theorem~\ref{main}.}
We first prove a cancellation theorem for words in free groups
(Section~\ref{sec:lift}). \enlargethispage*{12pt}
Combining this result with a construction
adapted from Braverman and Minzer~\cite{BM}, we obtain a uniform bound
for complex perturbations of the column law (Section~\ref{sec:analytic}).
We interpolate between the law of a constant column with marginal \(\pi\)
and \(\mu\), and allow the interpolation parameter to be complex.

In Section~\ref{sec:final} we suppose that~\eqref{hit} fails.
The uniform bound and the density Hales--Jewett theorem yield a
holomorphic limit of the perturbed probabilities with an isolated zero.
We then apply Lemma~\ref{deletions}, which combines conditioning on one
entry in each column with the hypergraph removal lemma.
Keeping the deleted sets fixed, we vary the column laws.
A second application of the uniform bound and a limiting argument yield
holomorphic quotients whose moduli tend uniformly to zero on a circle
about the isolated zero. Each quotient takes a value at least one
inside the circle, contradicting the maximum modulus principle.

\section{Simultaneous cancellation in free groups}\label{sec:lift}
The estimate in Section~\ref{sec:analytic} applies to a signed
measure represented by a word that cancels in each projection.
We show that every integral vector with zero marginals admits such
a representation after multiplication by a positive integer.

For a finite set \(S\), let \(F(S)\) be the free group on \(S\).
We identify its elements with reduced words in the generators and their
inverses. Write \(\ab:F(S)\to\ZZ^S\) for the abelianization map, so that
\(\ab(\omega)_s\) is the exponent sum of \(s\) in \(\omega\).
For a map \(x:S\to X\) between finite sets, let
\(F(x):F(S)\to F(X)\) be the homomorphism determined by
\(F(x)(s)=x(s)\) for \(s\in S\).

\begin{theorem}\label{lift}
Let \(x_i:E\to\mathcal X_i\), \(1\le i\le p\), be maps between finite
sets, with \(p\ge1\). If \(\lambda\in\ZZ^E\) satisfies
\[
 \sum_{e:\,x_i(e)=a}\lambda_e=0
 \qquad(i\in[p],\ a\in\mathcal X_i),
\]
there are an integer \(N\ge1\) and a word \(\omega\in F(E)\) such that
\[
            \ab(\omega)=N\lambda,\qquad
            F(x_i)(\omega)=1 \quad(i\in[p]).
\]
\end{theorem}

Theorem~\ref{lift} can also be proved using results of Belhia~\cite{Belhia,BelhiaMulti}.
We give a direct proof.

\begin{proof}
\textit{Reduction to balanced partitions.} For \(\lambda=0\) take the empty word and \(N=1\).
Assume \(\lambda\ne0\). We first replace each letter \(e\in E\) by
\(|\lambda_e|\) distinct copies, each carrying the sign of \(\lambda_e\).
This reduces the problem to exponent vectors with entries in \(\{-1,1\}\).
Summing the hypothesis for \(i=1\) over \(a\in\mathcal X_1\)
gives \(\sum_e\lambda_e=0\). Thus
\[
 m:=\sum_{e\in E}\max(\lambda_e,0)
   =\sum_{e\in E}\max(-\lambda_e,0)\ge1.
\]
Let \(S_+,S_-\) be disjoint sets of cardinality \(m\) and put
\(S=S_+\cup S_-\). Choose a map \(\psi:S\to E\) such that
\[
 |S_+\cap \psi^{-1}(e)|=\max(\lambda_e,0),\qquad
 |S_-\cap \psi^{-1}(e)|=\max(-\lambda_e,0).
\]
Define \(v\in\ZZ^S\) by \(v_s=1\) for \(s\in S_+\) and \(v_s=-1\) for
\(s\in S_-\). We call a partition \(P\) of \(S\) \emph{balanced} if
every block contains equally many elements of \(S_+\) and \(S_-\).
Let \(\PP\) denote the set of all balanced partitions of \(S\).
Put \(D=F(S)\). For \(P\in\PP\) let \(p_P:D\to F(P)\) send each
letter to its block and put \(R_P=\ker p_P\).
The nonempty fibres of \(x_i\circ \psi\) form a partition in \(\PP\),
since for every \(a\in\mathcal X_i\)
\[
 \sum_{s:\,x_i(\psi(s))=a} v_s =\sum_{e:\,x_i(e)=a}\lambda_e=0 .
\]
We shall construct a single word that cancels under the projection
associated with every balanced partition of \(S\). It suffices to find
\(u\in\bigcap_{P\in\PP}R_P\) with \(\ab(u)=Nv\) for some integer \(N\ge1\).
Indeed, for \(\omega=F(\psi)(u)\) we have
\(\ab(\omega)_e=\sum_{s:\,\psi(s)=e}Nv_s=N\lambda_e\).
For the partition \(P\) into fibres of \(x_i\circ \psi\), let
\(y_i:P\to\mathcal X_i\) send each block to the common value of
\(x_i\circ \psi\) on it. Then \(F(x_i)\mathbin{\circ}F(\psi)=F(y_i)\mathbin{\circ}p_P\), so
\(F(x_i)(\omega)=1\).

\smallskip\noindent
\textit{Induction on the number of blocks.} For \(1\le r\le m\), let
\(\PP_r=\{P\in\PP:|P|=r\}\) and
\(\PP_{\le r}=\bigcup_{j=1}^r\PP_j\).
We prove by induction on \(r\) that there exist a positive integer \(N_r\)
and a word \(z_r\in D\) such that
\[
 \ab(z_r)=N_rv,\qquad p_P(z_r)=1\quad\text{for every }P\in\PP_{\le r}.
\]
Every block of a balanced partition meets \(S_+\), so
\(\PP_{\le m}=\PP\) and the case \(r=m\) gives the desired conclusion.

For \(r=1\), the only partition is \(P=\{S\}\). Fix any ordering
\(s_1,\ldots,s_{2m}\) of \(S\) and put
\(z_1=s_1^{v_{s_1}}\cdots s_{2m}^{v_{s_{2m}}}\).
Then \(\ab(z_1)=v\). Writing \(a\) for the generator of \(F(P)\)
corresponding to the block \(S\), we have
\[
 p_P(z_1)=a^{\sum_{s\in S}v_s}=a^{m-m}=1.
\]
Thus the assertion holds with \(N_1=1\).

Suppose \(2\le r\le m\) and assume the assertion for \(r-1\). Put
\[
 V:=\bigcap_{P\in\PP_{\le r-1}}R_P,\qquad
 U_P:=p_P(V)\quad(P\in\PP_r).
\]
By induction, \(z_{r-1}\in V\) and \(\ab(z_{r-1})=N_{r-1}v\).
We seek a word in \(V\) whose image under \(p_P\) is trivial for every
\(P\in\PP_r\) and whose exponent vector is a positive multiple of \(v\).

For subgroups \(H,K\) of a group \(L\) write
\([H,K]=\langle[h,k]:h\in H,\,k\in K\rangle\), where
\([h,k]=hkh^{-1}k^{-1}\).
Put \(L^{(0)}=L\) and
\(L^{(d+1)}=[L^{(d)},L^{(d)}]\) for \(d\ge0\).
Recall that \(L/[L,L]\) is abelian and that every homomorphism
from \(L\) to an abelian group is trivial on \([L,L]\).

The construction has two steps. First we modify \(z_{r-1}\) so that
each image \(p_P(z_{r-1})\), \(P\in\PP_r\), is replaced by an element
arbitrarily deep in the derived series of \(U_P\). We then cancel each
new image in turn, preserving all other projections in \(\PP_{\le r}\).

Fix \(P\in\PP_r\).
If \(Q\in\PP_{\le r}\setminus\{P\}\), let \(P\vee Q\) be the partition
given by the equivalence relation generated by those of \(P\) and \(Q\).
Each block is a union of blocks of \(P\), so
\(P\vee Q\in\PP\). Also
\(|P\vee Q|<r\), since otherwise \(Q\) would refine \(P\) and
\(|Q|\le r\) would force \(P=Q\).
The kernel \(R_P\) is normally generated by \(ss'^{-1}\) for \(s,s'\)
in a common block of \(P\), since the quotient by these
relations is free on the blocks.
Since \(P\) and \(Q\) both refine \(P\vee Q\), we have
\(R_PR_Q\subseteq R_{P\vee Q}\). Conversely, if \(s,s'\) belong to
the same block of \(P\vee Q\), there is a sequence
\[
 s=s_0,s_1,\ldots,s_t=s'
\]
such that each two consecutive letters belong to a common block
of \(P\) or of \(Q\). Hence
\[
 ss'^{-1}=\prod_{j=1}^t s_{j-1}s_j^{-1}\in R_PR_Q.
\]
Since \(R_PR_Q\) is normal in \(D\) and these elements normally
generate \(R_{P\vee Q}\), the reverse inclusion follows. Thus
\begin{equation}\label{join}
        V\subseteq R_{P\vee Q}=R_PR_Q,\qquad U_P\subseteq p_P(R_Q).
\end{equation}
Indeed, if \(a\in U_P\), choose \(x\in V\) with \(p_P(x)=a\).
Since \(x\in R_PR_Q\), we may write \(x=yz\) with \(y\in R_P\) and
\(z\in R_Q\). Then \(a=p_P(x)=p_P(y)p_P(z)=p_P(z)\).
A word \(A\in D\) is called a \emph{lift} of \(a\in F(P)\) under
\(p_P\) if \(p_P(A)=a\). We have just shown that every \(a\in U_P\)
has a lift in \(R_Q\).
In Claim~2 we extend this observation to several projections
simultaneously.

\smallskip\noindent
Let \(\Gamma\) be the group of permutations of \(S\) preserving the
unordered pair \(\{S_+,S_-\}\). Write \(\epsilon(g)=1\) if \(gS_+=S_+\)
and \(-1\) otherwise. The action on the two sets gives
\(\epsilon(gh)=\epsilon(g)\epsilon(h)\). Relabelling the letters
induces actions on \(D\) and on \(\ZZ^S\), with
\((gv)_s=v_{g^{-1}s}=\epsilon(g)v_s\). Since \(g\) preserves or
interchanges \(S_+\) and \(S_-\), the map \(Q\mapsto gQ=\{gB:B\in Q\}\)
permutes each \(\PP_j\). \(g\) sends the defining
relations of \(R_Q\) to those of \(R_{gQ}\), so
\(g(R_Q)=R_{gQ}\) and \(g(V)=V\).

\enlargethispage*{8pt}
\smallskip\noindent
\textit{Claim 1.} For every \(d\ge0\) there exists a word \(u_d\in V\)
with \(\ab(u_d)=|\Gamma|^dN_{r-1}v\) such that
\begin{equation}\label{derived}
         p_P(h(u_d))\in U_P^{(d)}
         \qquad(P\in\PP_r,\ h\in\Gamma).
\end{equation}
Although we shall eventually use~\eqref{derived} only for \(h=1\), the
induction requires control of all the translates \(h(u_d)\).

For the base case \(d=0\), take
\(u_0=z_{r-1}\). Since \(h(V)=V\), we have \(h(u_0)\in V\), so
\(p_P(h(u_0))\in p_P(V)=U_P^{(0)}\). The required exponent vector
is \(\ab(u_0)=N_{r-1}v\).

Suppose the claim holds for \(d\). Fix an order on \(\Gamma\) and put
\[
 u_{d+1}=\prod_{g\in\Gamma}g(u_d)^{\epsilon(g)}.
\]
Every factor belongs to \(V\) by invariance, hence so does \(u_{d+1}\).
Relabelling commutes with abelianization, so that
\(\ab(g(u_d))=g(\ab(u_d))\). Since \(gv=\epsilon(g)v\), the two signs cancel in each term of the
following sum, giving
\[
  \ab(u_{d+1})
  =\sum_{g\in\Gamma}\epsilon(g)g(\ab(u_d))
  =\sum_{g\in\Gamma}\epsilon(g)^2|\Gamma|^dN_{r-1}v=|\Gamma|^{d+1}N_{r-1}v .
\]

It remains to prove~\eqref{derived} at level \(d+1\).
Fix \(P\in\PP_r\) and \(h\in\Gamma\). Since \(P\) is balanced, we can
pair the letters of opposite signs within each block of \(P\). The resulting
involution \(\tau_P\in\Gamma\) satisfies
\(\epsilon(\tau_P)=-1\) and \(p_P\mathbin{\circ}\tau_P=p_P\).
We have, in the chosen order,
\[
 p_P(h(u_{d+1}))=\prod_{g\in\Gamma}p_P(hg(u_d))^{\epsilon(g)}.
\]
Left multiplication by \(h^{-1}\tau_P h\) pairs each \(g\) with
\(g'=h^{-1}\tau_P h g\). This involution has no fixed points
since \(\tau_P\ne 1\), and
\[
 \epsilon(g')=-\epsilon(g),\qquad
 p_P(hg'(u_d))=p_P(\tau_P hg(u_d))=p_P(hg(u_d)).
\]
Every factor belongs to \(U_P^{(d)}\) by induction, since
\(hg\in\Gamma\). The factors indexed by \(g,g'\) are inverses.
They need not be adjacent, but their images commute in the abelian
quotient \(U_P^{(d)}/U_P^{(d+1)}\). Multiplying these images in pairs gives
\[
 p_P(h(u_{d+1}))\,U_P^{(d+1)}=U_P^{(d+1)}.
\]
This proves~\eqref{derived} at level \(d+1\) and completes the proof of Claim~1.

\smallskip\noindent
\textit{Claim 2.} Fix \(P\in\PP_r\). Let \(d\ge0\) and let
\(\mathcal S\subseteq\PP_{\le r}\setminus\{P\}\) with \(|\mathcal S|\le2^d\).
For every \(a\in U_P^{(d)}\) there exists \(A\in D^{(d)}\) such that
\begin{equation}\label{correction}
 p_P(A)=a,\qquad p_Q(A)=1\quad(Q\in\mathcal S).
\end{equation}
We prove this claim by a separate induction on \(d\).
When \(d=0\), the family \(\mathcal S\) has at most one member.
If \(\mathcal S=\varnothing\), any lift of \(a\) to \(V\subseteq D^{(0)}\)
will do. If \(\mathcal S=\{Q\}\), then \eqref{join} gives
\(a\in U_P\subseteq p_P(R_Q)\), so we can take \(A\in R_Q\).

Now suppose \(d\ge1\) and the claim holds for \(d-1\).
A commutator projects to the identity whenever either of its two
entries does. This allows us to double the number of projections
that we can make trivial at each step.
Split \(\mathcal S=\mathcal S_1\sqcup\mathcal S_2\)
into two possibly empty parts with \(|\mathcal S_i|\le2^{d-1}\).
First consider a commutator \(a=[a_1,a_2]\) with
\(a_1,a_2\in U_P^{(d-1)}\). By the induction hypothesis choose
\[
 A_i\in D^{(d-1)}\cap\bigcap_{Q\in\mathcal S_i}R_Q,\qquad
 p_P(A_i)=a_i\qquad(i=1,2).
\]
Then \([A_1,A_2]\in D^{(d)}\) and \(p_P([A_1,A_2])=[a_1,a_2]\).
For \(i\in\{1,2\}\) we have
\[
 Q\in\mathcal S_i\ \Longrightarrow\ p_Q(A_i)=1
 \ \Longrightarrow\ p_Q([A_1,A_2])=[p_Q(A_1),p_Q(A_2)]=1 .
\]
Thus \(A=[A_1,A_2]\) satisfies~\eqref{correction}.
The commutators \([a_1,a_2]\)
generate \(U_P^{(d)}\). For an arbitrary element of \(U_P^{(d)}\),
write it as a product of such commutators and their inverses.
Taking the same product of the corresponding lifts and their inverses
gives an element of \(D^{(d)}\) satisfying~\eqref{correction}, since
each projection is a homomorphism. This proves Claim~2.

\smallskip\noindent
\textit{Completion of the induction.} Choose \(d\ge1\) with \(2^d\ge|\PP_{\le r}|-1\).
The first condition ensures that the corrections have zero exponent
vector, while the second allows us to preserve all other projections.
Choose \(u_d\) as in Claim~1. Then \eqref{derived} with \(h=1\) gives
\(p_P(u_d)^{-1}\in U_P^{(d)}\) for every \(P\in\PP_r\).
For each such \(P\), apply Claim~2 with
\(\mathcal S=\PP_{\le r}\setminus\{P\}\) to obtain
\(c_P\in D^{(d)}\) such that
\[
 p_P(c_P)=p_P(u_d)^{-1},\qquad
 p_Q(c_P)=1\qquad(Q\in\PP_{\le r},\ Q\ne P).
\]
Put \(z_r=u_d\prod_{P\in\PP_r}c_P\), taking the \(c_P\) in any order.
For \(Q\in\PP_{\le r-1}\), we have \(p_Q(z_r)=p_Q(u_d)=1\) since
\(u_d\in V\). For \(Q\in\PP_r\), only \(c_Q\) can contribute, giving
\(p_Q(z_r)=p_Q(u_d)p_Q(c_Q)=1\).
Since \(d\ge1\), every \(c_P\) belongs to \([D,D]\), so
\[
 \ab(z_r)=\ab(u_d)=|\Gamma|^dN_{r-1}v.
\]
Taking \(N_r=|\Gamma|^dN_{r-1}\) completes the induction.
For \(r=m\) we obtain the required word \(\omega=F(\psi)(z_m)\) with \(N=N_m\).
\end{proof}

\section{A uniform bound for complex perturbations}\label{sec:analytic}
In Corollary~\ref{uniform} we write the difference of two column
laws with the same marginals as a linear combination of exponent
vectors of the words given by Theorem~\ref{lift}. For each fixed
representing word, Proposition~\ref{analytic} gives a bound uniform
in the number of columns and in the test functions. Lemma~\ref{sumdirs} combines the bounds and is
also used in the proof of Proposition~\ref{analytic}.

We recall three facts about holomorphic functions. For the maximum
modulus principle and the factorization at a zero see~\cite[Ch.~III,
Corollary~4.6 and Theorem~1.1]{complex}. Part~(2) follows from
Montel's theorem and the holomorphicity of locally uniform
limits~\cite[Ch.~VIII, Theorem~3.3 and Ch.~II, Theorem~5.2]{complex}.

\begin{theorem}\label{holomorphic}
Let \(U\subseteq\CC\) be open and connected.
\begin{enumerate}
\item If \(f\) is holomorphic on \(U\) and \(K\subset U\) is a
closed disc or closed annulus, then
\(\max_K|f|=\max_{\partial K}|f|\).
\item If \(f_j:U\to\CC\), \(j\ge1\), are holomorphic and
\(\sup_{j\ge1,\,z\in U}|f_j(z)|<\infty\), then there are
a subsequence \((f_{j_\ell})_{\ell\ge1}\) and a holomorphic
function \(f:U\to\CC\) such that, for every nonempty compact \(K\subset U\),
\[
 \lim_{\ell\to\infty}\max_{z\in K}|f_{j_\ell}(z)-f(z)|=0.
\]
\item If \(f\) is holomorphic on \(U\), \(f\not\equiv0\) and
\(f(a)=0\), \(a\in U\), then near \(a\)
\[
 f(z)=(z-a)^d g(z)\qquad
 (d\in\ZZ,\ d\ge1,\ g\ \text{holomorphic},\ g(a)\ne0).
\]
In particular, the zeros of \(f\) are isolated.
\end{enumerate}
\end{theorem}

A law on a finite set is positive if it assigns positive mass to each point.
For \(p\ge1\), let \(E,\mathcal X_1,\ldots,\mathcal X_p\)
be finite sets and \(x_i:E\to\mathcal X_i\) maps. For
\(\mathbf e=(\mathbf e_{\cdot,1},\ldots,\mathbf e_{\cdot,n})\in E^n\) put
\[
 x_i(\mathbf e)=\bigl(x_i(\mathbf e_{\cdot,j})\bigr)_{j=1}^n
 \in\mathcal X_i^n \qquad(i\in[p]).
\]
We allow \(n=0\), with \(E^0\) consisting of
the empty word.
For \(w:E\to\CC\) write
\(w^{\otimes n}(\mathbf e)=\prod_{j=1}^n w(\mathbf e_{\cdot,j})\),
with the empty product equal to one. For functions \(f_i:\mathcal X_i^n\to\CC\)
with \(\|f_i\|_\infty\le1\), put
\[
 P_n(w)=\sum_{\mathbf e\in E^n}w^{\otimes n}(\mathbf e)
                         \prod_{i=1}^p f_i(x_i(\mathbf e)).
\]
We first show how to combine bounds for individual perturbations.

\begin{lemma}\label{sumdirs}
Let \(d\ge1\) and let \(\xi_1,\ldots,\xi_d\in\RR^E\) satisfy
\(\sum_{e\in E}\xi_j(e)=0\) for \(j\in[d]\).
Suppose that for every compact set \(K\) of positive laws on \(E\)
there is \(R>0\) such that, for all \(n\ge0\) and all
\(f_i:\mathcal X_i^n\to\CC\) with \(\|f_i\|_\infty\le1\),
\[
 |P_n(\nu+z\xi_j)|\le1
 \qquad(\nu\in K,\ z\in\CC,\ |z|\le R,\ j\in[d]).
\]
Then for every such \(K\) there is \(r>0\) such that, for all
these \(n\) and \(f_i\),
\[
 \left|P_n\left(\nu+\sum_{j=1}^d z_j\xi_j\right)\right|\le1
 \qquad(\nu\in K,\ z\in\CC^d,\ \max_{j\in[d]}|z_j|\le r).
\]
\end{lemma}
\begin{proof}
Induct on \(d\), the case \(d=1\) being the hypothesis.
For \(d\ge2\) take \(K\ne\varnothing\). Since \(E\) is finite and \(K\)
is compact, the least mass of a point over \(K\) is positive. Choose
\(\delta>0\) and define \(K_\delta\) by
\[
 \delta\sum_{j=1}^d\|\xi_j\|_\infty
 <\min_{\nu\in K,\,e\in E}\nu(e),\qquad
 K_\delta=\left\{\nu+\sum_{j=1}^d s_j\xi_j:
 \nu\in K,\ s\in[-\delta,\delta]^d\right\}.
\]
The set \(K_\delta\) is the continuous image of
\(K\times[-\delta,\delta]^d\), hence compact, and its elements are
positive by the choice of \(\delta\) and have mass one since each
\(\xi_j\) has mass zero.
On \(K_\delta\) take \(r_1\) from the
hypothesis for \(\xi_1\). Since the hypothesis for
\(\xi_2,\ldots,\xi_d\) holds on every compact set of positive laws,
induction gives a common radius \(r_2\) for their simultaneous
perturbations on \(K_\delta\).

For \(z\in\CC^d\) we choose functions \(b_j\) on \(1/2\le|t|\le2\)
with \(b_j(\mathrm i)=z_j\) so that \(b_1\) is real on the inner
circle and \(b_2,\ldots,b_d\) are real on the outer circle.
For \(a_1=1/2\) and \(a_2=\cdots=a_d=2\) put
\[
 b_j(t)=\Re z_j+\Im z_j\,\frac{t+a_j^2/t}{1-a_j^2}.
\]
At \(t=\mathrm i\) the numerator \(t+a_j^2/t\) is
\(\mathrm i(1-a_j^2)\), so \(b_j(\mathrm i)=z_j\).
On \(|t|=a_j\) we have \(a_j^2/t=\overline t\), so \(b_j(t)\) is real.
Throughout the annulus, \(|t|,|1/t|\le2\) give
\[
 |b_j(t)|\le |z_j|\left(1+\frac{2+2a_j^2}{|1-a_j^2|}\right)
 =\tfrac{13}{3}|z_j|\le 5|z_j|.
\]
Choose \(r>0\) with \(5r\le\min(\delta,r_1,r_2)\) and let \(|z_j|\le r\).
For \(\nu\in K\) put
\(\phi(t)=P_n(\nu+\sum_j b_j(t)\xi_j)\).
Since \(P_n\) is a polynomial and each \(b_j\) is holomorphic on
\(\CC\setminus\{0\}\), so is \(\phi\). By the choice of \(r\),
\[
 \begin{aligned}
 |t|=1/2 &\quad\Longrightarrow\quad
 \nu+b_1(t)\xi_1\in K_\delta,\qquad
 \max_{2\le j\le d}|b_j(t)|\le r_2,\\
 |t|=2 &\quad\Longrightarrow\quad
 \nu+\sum_{j=2}^d b_j(t)\xi_j\in K_\delta,\qquad
 |b_1(t)|\le r_1.
 \end{aligned}
\]
The induction hypothesis on the inner circle and the assumption
for \(\xi_1\) on the outer circle give \(|\phi|\le1\) on the boundary.
Since \(b_j(\mathrm i)=z_j\), Theorem~\ref{holomorphic}(1) gives
\[
 \left|P_n\left(\nu+\sum_{j=1}^d z_j\xi_j\right)\right|
 =|\phi(\mathrm i)|\le \max_{|t|\in\{1/2,2\}}|\phi(t)|\le1 .
\]
\end{proof}

We now establish the bound for a single perturbation arising from a word
that cancels under every projection. Write \(\delta_e\) for the unit mass at \(e\).

\begin{proposition}\label{analytic}
Let \(L\ge0\) and \((e_\ell,\varepsilon_\ell)_{\ell=1}^L\in
(E\times\{1,-1\})^L\).
Put \(\omega=\prod_{\ell=1}^L e_\ell^{\varepsilon_\ell}\) and identify
its exponent vector with the signed measure
\(\lambda=\sum_{\ell=1}^{L}\varepsilon_\ell\delta_{e_\ell}\).
Suppose that
\begin{equation}\label{freewords}
 \prod_{\ell=1}^L x_i(e_\ell)^{\varepsilon_\ell}=1
 \quad\text{in }F(\mathcal X_i)
 \qquad(i\in[p]).
\end{equation}
For each compact set \(K\) of positive laws on \(E\) there exists
\(r>0\) such that, for all \(n\ge0\) and all
\(f_i:\mathcal X_i^n\to\CC\) with \(\|f_i\|_\infty\le1\),
\[
 |P_n(\nu+z\lambda)|\le1
 \qquad(\nu\in K,\ z\in\CC,\ |z|\le r).
\]
\end{proposition}

\begin{proof}
Under the homomorphism \(F(\mathcal X_1)\to\ZZ\) sending each
generator to \(1\), equation~\eqref{freewords} for \(i=1\) gives \(\sum_e\lambda(e)=\sum_{\ell=1}^L\varepsilon_\ell=0\).
Assume \(K\ne\varnothing\). When \(n=0\) we have
\(P_0(w)=\prod_i f_i(\varnothing)\) for every \(w\), where
\(\varnothing\) denotes the empty word. We may thus take \(n\ge1\).
If \(L=0\), then \(\lambda=0\) and
\(|P_n(\nu)|\le\sum_{\mathbf e\in E^n}\nu^{\otimes n}(\mathbf e)=1\).

\smallskip\noindent
\textit{Induction on reduced prefix lengths.}
For \(L>0\) we adapt the gluing construction and the lexicographic
induction of Braverman and Minzer~\cite[Sections~3.1--3.2]{BM},
in particular the proof of their Lemma~3.3.
For a word \(\omega\) let \(|\omega|_{\rm red}\) be its length after reduction.
Put
\[
 h_i(\ell)=\left|\prod_{s=1}^{\ell}x_i(e_s)^{\varepsilon_s}\right|_{\rm red}
 \quad(0\le\ell\le L),\qquad
 {h_i=(h_i(1),\ldots,h_i(L)),}\qquad
 h=\max_{1\le i\le p}^{\rm lex}h_i .
\]
Set \(h(0)=0\). For fixed \(L\) there are only finitely many
possible sequences \(h\), since each entry lies in \(\{0,\ldots,L\}\).
We induct on \(h\) in lexicographic order, simultaneously for all
sets, lists of length \(L\), maps and values of \(p\). We keep all
\(L\) positions in each new list even when some terms in the signed
measure cancel. Thus we can compare the new sequences with \(h\)
even when the underlying set and the number of maps change.

Let \(I=\{i\in[p]:h_i=h\}\) and put
\[
 u:E\longrightarrow\prod_{i\in I}\mathcal X_i,\qquad
 u(e)=(x_i(e))_{i\in I},\qquad
 u(\mathbf e)=\bigl(u(\mathbf e_{\cdot,j})\bigr)_{j=1}^n .
\]
For \(i\in I\), the first \(\ell-1\) letters form a word of length
\(h(\ell-1)\) after reduction. Multiplication on the right by
\(x_i(e_\ell)^{\varepsilon_\ell}\) either appends one letter or
cancels the last letter of the reduced word. The respective increments
\(h(\ell)-h(\ell-1)\) are \(1\) and \(-1\). In the latter case pair
\(\ell\) with the largest unpaired index less than \(\ell\), the
index of the cancelled letter. Thus the pairing depends only on \(h\). Two pairs \((a,b),(c,d)\) cannot satisfy \(a<c<b<d\),
since at \(b\) the index \(c>a\) would still be unpaired.
By~\eqref{freewords}, \(h(L)=0\), so every position belongs to a
pair. For each pair \((a,b)\),
\[
 \varepsilon_a=-\varepsilon_b,\qquad
 x_i(e_a)=x_i(e_b)\quad(i\in I).
\]
Consequently \(u(e_a)=u(e_b)\) and
\(\sum_{e:u(e)=y}\lambda(e)=0\) for every \(y\in u(E)\).
For \(\nu\in K\) and \(z\in\CC\) put \(w=\nu+z\lambda\) and let \(m\) be the law
of \(u\) under \(\nu\). Then
\[
 m(y)=\sum_{u(e)=y}\nu(e)=\sum_{u(e)=y}w(e)>0\qquad(y\in u(E)).
\]
For \(\mathbf y=(y_{1},\ldots,y_{n})\in u(E)^n\) we obtain
\[
 \sum_{u(\mathbf e)=\mathbf y}w^{\otimes n}(\mathbf e)
 =\prod_{j=1}^n\sum_{u(e)=y_{j}}w(e)
 =\prod_{j=1}^n m(y_{j})=m^{\otimes n}(\mathbf y).
\]
If \(I=[p]\), the product of the \(f_i\) is constant on each of
these fibres, so
\(|P_n(w)|\le\sum_{\mathbf y}m^{\otimes n}(\mathbf y)=1\).
This proves the base case. Indeed, if \(h\) is minimal, then each
\(h_i\) equals \(h\), since \(h_i\) is itself an admissible maximum
for the single map \(x_i\).

\smallskip\noindent
\textit{Reduction to smaller prefix sequences.}
Suppose \(I\ne[p]\). We use the Cauchy--Schwarz inequality to eliminate
the maps indexed by \(I\). For the remaining maps we construct two
lists whose reduced prefix lengths precede \(h\) in lexicographic order.
For each pair \((a,b)\) with \(a<b\) put
\(\tau(a)=\tau(b)=a\). Since \(u(e_\ell)=u(e_{\tau(\ell)})\), the
following matrix is supported on \(E'=\{(e,e')\in E^2:u(e)=u(e')\}\).
\[
 \lambda'=\sum_{\ell=1}^L\varepsilon_\ell
               \delta_{(e_\ell,e_{\tau(\ell)})},\qquad
 \sum_{e'}\lambda'(e,e')=\lambda(e),\qquad
 \sum_e\lambda'(e,e')=0.
\]
The first entries give the row sums. The column sums vanish
since paired positions have the same second entry and opposite signs.

Fix \(i\notin I\). The maps \((e,e')\mapsto x_i(e)\) and
\((e,e')\mapsto x_i(e')\) send the word for \(\lambda'\) to
\[
 \prod_{s=1}^L x_i(e_s)^{\varepsilon_s},
 \qquad
 \prod_{s=1}^L x_i(e_{\tau(s)})^{\varepsilon_s}.
\]
The first reduces to the identity by~\eqref{freewords}. In the
second, both members of each pair use the same generator with opposite
exponents. Since the pairs do not cross, cancelling the innermost
pairs successively reduces this word to the identity.

Put \(\ell_{i}=\min\{j\in[L]:h_i(j)\ne h(j)\}\).
Since \(h_i<h\) in lexicographic order and the increments are \(\pm1\),
\[
 h_i(\ell_{i})=h_i(\ell_{i}-1)-1=h(\ell_{i}-1)-1=h(\ell_{i})-2 .
\]
For each \(s<\ell_{i}\) where \(h\) decreases, the two sequences
have prescribed the same cancellations through \(s\). Hence \(x_i(e_s)^{\varepsilon_s}\)
cancels the letter from \(\tau(s)\), and
\(x_i(e_s)=x_i(e_{\tau(s)})\). At every increase of \(h\), including
\(s=\ell_{i}\), we have \(\tau(s)=s\). Consequently
\[
 \prod_{s=1}^j x_i(e_{\tau(s)})^{\varepsilon_s}
 =\prod_{s=1}^j x_i(e_s)^{\varepsilon_s}
 \qquad(1\le j\le\ell_{i}).
\]
The two reduced prefix lengths equal \(h(j)\) for \(j<\ell_{i}\) and
\(h(\ell_{i})-2\) for \(j=\ell_{i}\). Thus both sequences strictly precede
\(h\).
The list for \((\lambda')^{\mathsf T}\) is obtained by
interchanging \(e_s\) and \(e_{\tau(s)}\) in every ordered pair. This
exchanges the two projected words, so the same strict inequalities hold.

\enlargethispage*{10pt}
\smallskip\noindent
\textit{Construction of the Hermitian matrix.}
We construct a Hermitian matrix \(B_z\) supported on \(E'\) with
row sums \(w\). We need \(B_0\) to have strictly positive entries
on \(E'\) for Lemma~\ref{sumdirs} and \(B_z\) to be positive definite
for the Cauchy--Schwarz inequality.
Draw \(e\) according to \(\nu\). With probability \(1/2\) take
\(e'=e\), and otherwise draw \(e'\) according to \(\nu\) conditioned
on \(u(e')=u(e)\).
For \((e,e')\in E'\) the resulting joint law \(B_0\) and its
perturbation \(B_z\) are given by
\[
 B_0(e,e')=\frac{\nu(e)}2\ind_{\{e=e'\}}
       +\frac{\nu(e)\nu(e')}{2m(u(e))},\qquad
 B_z=B_0+z\lambda'+\bar z(\lambda')^{\mathsf T},
\]
where \(B_0\) is zero outside \(E'\). Since
\(\sum_{e':u(e')=u(e)}\nu(e')=m(u(e))\),
\[
 \sum_{e'}B_0(e,e')=\frac{\nu(e)}2+
   \frac{\nu(e)}{2m(u(e))}m(u(e))=\nu(e).
\]
By the row and column sums of \(\lambda'\),
\(\sum_{e'} B_z(e,e')=\nu(e)+z\lambda(e)=w(e)\).
Let \(\delta=\min_{\nu\in K,\,e\in E}\nu(e)>0\).
For \(a\in\CC^E\), with \(a^*\) denoting conjugate transpose,
\[
 2a^*B_0a=\sum_e\nu(e)|a_e|^2+
 \sum_{y\in u(E)}\frac{1}{m(y)}\left|\sum_{u(e)=y}\nu(e)a_e\right|^2
 \ge\delta\|a\|_2^2.
\]
By the definition of \(\lambda'\),
\[
 |a^*\lambda'a|
 =\left|\sum_{\ell=1}^L\varepsilon_\ell
           \overline{a_{e_\ell}}\,a_{e_{\tau(\ell)}}\right|
 \le\sum_{\ell=1}^L |a_{e_\ell}|\,|a_{e_{\tau(\ell)}}|
 \le L\|a\|_2^2.
\]
The matrix \(B_0\) is real symmetric, as \(m(u(e))=m(u(e'))\)
on \(E'\). Since \(\lambda'\) is real, \((\lambda')^{\mathsf T}=(\lambda')^*\),
so \(B_z\) is Hermitian. For \(|z|\le\delta/(8L)\),
\[
 a^*B_z a=a^*B_0a+2\Re\bigl(z\,a^*\lambda'a\bigr)
 \ge(\delta/2-2L|z|)\|a\|_2^2\ge(\delta/4)\|a\|_2^2 .
\]
Thus \(B_z\) is positive definite. Writing \(B_z=R^*R\) with \(R\)
invertible gives
\(C:=B_z^{\otimes n}=(R^{\otimes n})^*R^{\otimes n}\),
which is positive definite as well.

\smallskip\noindent
\textit{Cauchy--Schwarz and completion of the induction.}
Define \(\mathbf f,\mathbf g\in\CC^{E^n}\) and \(g_0:u(E)^n\to\CC\) by
\[
 \mathbf f(\mathbf e)=\prod_{i\notin I}\overline{f_i(x_i(\mathbf e))},
 \qquad
 \mathbf g(\mathbf e)=\prod_{i\in I}f_i(x_i(\mathbf e))=:g_0(u(\mathbf e)).
\]
If \(C(\mathbf e,\mathbf e')\ne0\), then \(u(\mathbf e)=u(\mathbf e')\),
so \(\mathbf g(\mathbf e')=\mathbf g(\mathbf e)\). Hence
\[
 (C\mathbf g)(\mathbf e)=\mathbf g(\mathbf e)\prod_{j=1}^n\sum_{e'\in E}B_z(\mathbf e_{\cdot,j},e')
 =w^{\otimes n}(\mathbf e)\mathbf g(\mathbf e).
\]
Since \(\overline{\mathbf f(\mathbf e)}\mathbf g(\mathbf e)=\prod_i f_i(x_i(\mathbf e))\),
\[
 \mathbf f^*C\mathbf g=\sum_{\mathbf e\in E^n}w^{\otimes n}(\mathbf e)
                    \overline{\mathbf f(\mathbf e)}\mathbf g(\mathbf e)=P_n(w).
\]
Grouping the terms of \(\mathbf g^*C\mathbf g\) by \(u(\mathbf e)\) and using
the sums of \(w^{\otimes n}\) on the fibres gives
\[
 \mathbf g^*C\mathbf g=\sum_{\mathbf y\in u(E)^n}m^{\otimes n}(\mathbf y)
                  |g_0(\mathbf y)|^2\le1.
\]
Apply the Cauchy--Schwarz inequality to
\(\langle v_1,v_2\rangle_C=v_{1}^*Cv_2\). Then
\[
 |P_n(w)|^2\le(\mathbf f^*C\mathbf f)(\mathbf g^*C\mathbf g)\le \mathbf f^*C\mathbf f.
\]
Let \(\widetilde P_{n}\) be the polynomial obtained by replacing \(E\) with \(E'\)
and using, for each \(i\notin I\), the maps \((e,e')\mapsto x_i(e)\) and
\((e,e')\mapsto x_i(e')\) and the functions \(f_i\),
\(\overline{f_i}\), respectively. Expanding the quadratic form gives
\[
 \mathbf f^*C\mathbf f=\sum_{(\mathbf e,\mathbf e')\in(E')^n}
 \left(\prod_{j=1}^n B_z(\mathbf e_{\cdot,j},\mathbf e'_{\cdot,j})\right)
 \prod_{i\notin I}f_i(x_i(\mathbf e))\overline{f_i(x_i(\mathbf e'))}=\widetilde P_{n}(B_z).
\]

For the \(2(p-|I|)\) maps defining \(\widetilde P_{n}\), the sequences of reduced
prefix lengths for both \(\lambda'\) and \((\lambda')^{\mathsf T}\)
strictly precede \(h\). Both lists have length \(L\) and both
words project to the identity under every one of these maps.
For each compact set of positive laws on \(E'\) we may therefore apply
induction to both lists and take the smaller of the two radii.
Both bounds hold uniformly for functions of sup norm at most one
chosen independently for the \(2(p-|I|)\) maps.
This verifies the hypothesis of Lemma~\ref{sumdirs}.

The matrices \(B_0\) are entrywise positive on \(E'\), have total mass
\(\sum_e\nu(e)=1\) and depend continuously on \(\nu\in K\). They therefore
form a compact set of probability laws with full support on \(E'\).
Lemma~\ref{sumdirs} applied to this set gives \(r_0>0\), independent
of \(n,\nu\) and the functions, such that
\[
 |\widetilde P_{n}(B_0+z_1\lambda'+z_2(\lambda')^{\mathsf T})|\le1
 \qquad(|z_1|,|z_2|\le r_0).
\]
We may now take \(z_1=z\) and \(z_2=\bar z\). Since
\(\widetilde P_{n}(B_z)=\mathbf f^*C\mathbf f\) is real and nonnegative for \(|z|\le\delta/(8L)\),
we obtain \(|P_n(w)|^2\le \widetilde P_{n}(B_z)\le1\) for
\(|z|\le\min\{r_0,\delta/(8L)\}\).
\end{proof}

\subsection*{The line through the diagonal law}
Assume~\eqref{positive}. Replacing \(\Omega\) by \(\sppt\pi\) and
\(A\) by \(A\cap(\sppt\pi)^n\) leaves the probabilities in~\eqref{hit}
unchanged. We make this restriction, so that \(\sppt\pi=\Omega\).
For \(S\sim\pi\) let \(\del\) be the law of
\((S,\ldots,S)\) on \(\Omega^k\). Put \(E=\sppt\mu\).
By~\eqref{positive}, \(\sppt\del\subseteq E\).
Put
\[
             \mu_z=\del+z(\mu-\del)\qquad(z\in\CC).
\]
For \(\mu=\del\) all rows coincide, so the probability in~\eqref{hit}
is \(\pi^{\otimes n}(A)\).
Henceforth assume \(\mu\ne\del\). For each \(x\in\Omega\) the function
\[
 t\longmapsto (1-t)\pi(x)+t\mu(x,\ldots,x)
\]
is affine and positive at both endpoints of \([0,1]\). By continuity
and finiteness of \(\Omega\), all these functions stay positive on
\([0,b)\) for some \(b>1\). Off the diagonal, \(\mu_t(e)=t\mu(e)\).
Thus for \(0<t<b\) the measure \(\mu_t\) is positive on \(E\).
It has mass one and common marginal \(\pi\) by linearity.
For an array \(\mathbf e\in E^n\) write
\[
 \mathbf e_{\cdot,j}=(\mathbf e_{r,j})_{r=1}^k,\qquad
 \mathbf e_r=(\mathbf e_{r,j})_{j=1}^n
\]
for its \(j\)-th column and \(r\)-th row.
Combining Theorem~\ref{lift} with Lemma~\ref{sumdirs} and
Proposition~\ref{analytic} gives the uniform bound needed in
Section~\ref{sec:final}.

\begin{corollary}\label{uniform}
There is a connected open neighbourhood \(U\) of \((0,b)\) in \(\CC\)
such that, for every \(z\in U\), \(n\ge0\) and \(f_r:\Omega^n\to\CC\)
with \(\|f_r\|_\infty\le1\),
\[
 \left|\sum_{\mathbf e\in E^n}\mu_z^{\otimes n}(\mathbf e)
                    \prod_{r=1}^k f_r(\mathbf e_r)\right|\le1.
\]
\end{corollary}
\begin{proof}
For \(e=(e_1,\ldots,e_k)\in E\), let
\[
 M_{(r,a),e}=\ind_{\{e_r=a\}}\qquad ((r,a)\in[k]\times\Omega).
\]
The two laws have equal marginals, so
\[
 (M(\mu-\del))_{(r,a)}
  =\sum_{e:\,e_r=a}(\mu(e)-\del(e))=\pi(a)-\pi(a)=0 .
\]
Since \(M\) has integer entries, row reduction over \(\mathbb Q\)
and clearing denominators give a basis of \(\ker_{\RR}M\) consisting of integral vectors.
Take \(p=k\), \(\mathcal X_r=\Omega\) and \(x_r(e)=e_r\), so that
\(x_r(\mathbf e)=\mathbf e_r\) and the sum in the statement is
\(P_n(\mu_z)\). By Theorem~\ref{lift} we may replace each basis vector
by a positive integer multiple that is the exponent vector of a word
satisfying~\eqref{freewords}. The resulting vectors \(\xi_1,\ldots,\xi_d\)
still form a basis over \(\RR\). Write
\[
 \mu-\del=\sum_{i=1}^d a_i\xi_i,\qquad a_i\in\RR .
\]
As \(\mu-\del\ne0\), we have \(d\ge1\) and \(M_0:=\max_i|a_i|>0\).
On any compact set of positive laws on \(E\), the minimum of the
\(d\) radii given by Proposition~\ref{analytic} for \(\xi_i\)
is positive. Thus Lemma~\ref{sumdirs} applies to these measures of mass zero.

For \(0<t<b\) let \(r_t>0\) be the radius given by Lemma~\ref{sumdirs} for
\(\{\mu_t\}\).
Then
\[
 \mu_z=\mu_t+\sum_{i=1}^d(z-t)a_i\xi_i,
 \qquad |z-t|<r_t/M_0
 \ \Longrightarrow\ \max_i\left|(z-t)a_i\right|<r_t.
\]
Lemma~\ref{sumdirs} with coefficients \(z_i=(z-t)a_i\)
now gives \(|P_n(\mu_z)|\le1\) throughout the disc.
We may therefore take \(U=\bigcup_{0<t<b}\{z:|z-t|<r_t/M_0\}\).
This open set is connected since it contains \((0,b)\) and each
disc meets that interval.
\end{proof}

\section{Proof of Theorem~\ref{main} and applications}\label{sec:final}
\subsection*{Preliminary results}
For sufficiency we combine
Corollary~\ref{uniform} with the density Hales--Jewett theorem~\cite[Theorem~1.4]{DHJ} and
the hypergraph removal lemma.
A combinatorial line in \([k]^m\)
consists of the \(k\) words obtained by assigning a common letter to a
fixed nonempty set of positions and keeping all other letters fixed.

\begin{theorem}[Furstenberg and Katznelson~{\cite{FK}}, see~{\cite[Proposition~8.7]{DK}}]\label{dhj}
For \(k\ge2\) and \(0<\beta\le1\) there are an integer \(m\ge2\)
and a constant \(\theta>0\) such that, for every family of events
\((B_x)_{x\in[k]^m}\) in a probability space,
\[
 \min_{x\in[k]^m}\prb(B_x)\ge\beta
 \quad\Longrightarrow\quad
 \prb\Bigl(\bigcap_{x\in\mathcal L} B_x\Bigr)\ge\theta
 \quad\text{for some combinatorial line }\mathcal L\subseteq[k]^m .
\]
\end{theorem}

We use the following simplex case of Tao's hypergraph removal lemma~\cite{Tao}
(see also~\cite[Theorem~7.2]{DK} for the formulation with general product measures).

\begin{theorem}[Removal of simplices]\label{rem}
For \(k\ge3\) and \(0<\eps\le1\) there exists \(\eta=\eta(k,\eps)>0\)
with the following property. For \(i\in[k]\) let \(\lambda_i\) be
a probability measure on a finite set \(\mathcal V_i\). Put
\(\mathcal V=\prod_{i=1}^k\mathcal V_i\) and
\(\lambda=\bigotimes_{i=1}^k\lambda_i\).
For each \(r\in[k]\), let \(E_r\subseteq\mathcal V\) be a set whose
membership is determined by the coordinates other than \(r\).
If \(\lambda(\bigcap_{r=1}^k E_r)\le\eta\), there are
\(D_r\subseteq E_r\) with the same dependence on the coordinates, such that
\[
  \sum_{r=1}^k\lambda(D_r)\le\eps,\qquad
  \bigcap_{r=1}^k(E_r\setminus D_r)=\varnothing.
\]
\end{theorem}

\subsection*{A conditional application of the removal lemma}
We condition on one entry in each column and group the columns according
to the row of the conditioned entry. Keeping the sets supplied by
Theorem~\ref{rem} fixed, we vary the column law in one class at a time.

In the following lemma we assume \(k\ge3\), \eqref{positive},
\(\sppt\pi=\Omega\) and \(\mu\ne\del\). We retain the notation
\(E,\mu_z,b,U\) from Section~\ref{sec:analytic}.
For \(n\ge1\) and \(A\subseteq\Omega^n\), put
\[
 H_{n,A}(z)=\sum_{\mathbf e\in E^{n}}\mu_z^{\otimes n}(\mathbf e)
               \prod_{r=1}^k\ind_{A}(\mathbf e_r).
\]
For \(0<t<b\), \(H_{n,A}(t)\) is the probability that all rows belong
to \(A\) when the columns are independent with law \(\mu_t\).
Corollary~\ref{uniform} with \(f_1=\cdots=f_k=\ind_{A}\) gives
\(|H_{n,A}|\le1\) on \(U\).
For \(0<s<b\) and \(v\in\CC\), write \(a_s(v)=((k-1)s+v)/k\).

\begin{lemma}\label{deletions}
Let \(0<\eps\le1\) and \(\eta=\eta(k,\eps)\) be as in
Theorem~\ref{rem}. For every \(n\ge1\), \(A\subseteq\Omega^n\) and \(s\in(0,b)\) there
exists a polynomial \(F\in\CC[v]\) with \(\sup_{v\in U}|F(v)|\le k\)
such that
\begin{equation}\label{small}
 F(s)\ge H_{n,A}(s),\qquad
 0\le F(v)\le
 \min\left\{\eps+\frac{kH_{n,A}(s)}{\eta},\
 k H_{n,A}(a_s(v))\right\}
 \quad(0<v<b).
\end{equation}
\end{lemma}

\begin{proof}
\hspace{0pt}\textit{The conditional product space.}
For a word or array \(x\) indexed by \(I\subseteq[n]\)
and \(B\subseteq I\),
write \(x|_B=(x_i)_{i\in B}\) or \(x|_B=(x_{\cdot,i})_{i\in B}\),
respectively. For a complex measure \(\nu\) write
\(\nu^{\otimes B}=\bigotimes_{i\in B}\nu\), with the unit mass at
the empty word if \(B=\varnothing\).

Let \(X=(X_{r,i})_{r\in[k],\,i\in[n]}\) have law \(\mu_s^{\otimes n}\) and let
\(J=(J_1,\ldots,J_n)\) be independent of \(X\) and uniform on \([k]^n\). Denote
their joint law by \(\prb_s\) and the corresponding expectation by
\(\Exp_s\). For \(r\in[k]\) put
\[
 S=(X_{J_{i},i})_{i=1}^n,\qquad
 B_r=\{i\in[n]:J_{i}=r\},\qquad
 V_r=(X_{\cdot,i})_{i\in B_r}.
\]
Write \(E_r=\{X_r\in A\}\) and \(W=\bigcap_{r=1}^k E_r\).
For fixed \(J\) the entries \(S_i\) are independent with law
\(\pi\). In particular all \((J{},S)\in[k]^n\times\Omega^n\) have
positive probability. For \(\mathbf e\in E^n\) the conditional law factors as
\[
 \prb_s(X=\mathbf e\mid J{},S)
 =\prod_{i=1}^{n}
   \frac{\ind_{\{\mathbf e_{J_{i},i}=S_i\}}
       \mu_s(\mathbf e_{\cdot,i})}{\pi(S_i)}.
\]
Thus, given \(J{},S\), the arrays \(V_1,\ldots,V_k\) are
independent and \(V_r\) takes values in
\(\mathcal V_r=\{x\in E^{B_r}:x_r=S|_{B_r}\}\), a singleton if \(B_r=\varnothing\).
For fixed \((J,S)\) we also write \(E_r\) for the corresponding
subset of \(\prod_{a=1}^k\mathcal V_a\). The entries of row \(r\)
on \(B_r\) are prescribed by \(S\), whereas its entries on \(B_a\),
for \(a\ne r\), can be read from \(V_a\). Thus the event \(E_r\) depends only on
\((V_a)_{a\ne r}\).

\smallskip\noindent
\textit{Choice of the deleted sets.}
Let \(T=\prb_s(W\mid J{},S)\), so that \(\Exp_s T=H_{n,A}(s)\).
For each value of \((J{},S)\) with \(T\le\eta\), choose the events
\(D_r\) of Theorem~\ref{rem} for this conditional product. For \(T>\eta\)
take \(D_r=E_r\) for all \(r\). Since \((J{},S)\) takes only finitely
many values, fix one such choice \(D_r(J{},S)\) for each value at the
parameter \(s\) and put
\[
 R_r=\{(V_1,\ldots,V_k)\in D_r(J{},S)\}.
\]
In either case \(\bigcap_r(E_r\setminus D_r)=\varnothing\), so
\(W\subseteq\bigcup_r R_r\) for every
\((J{},X)\in[k]^n\times E^n\).
Moreover,
\[
 \sum_{r=1}^k\prb_s(R_r\mid J{},S)\le
 \begin{cases}
  \eps & \text{if }T\le\eta,\\
  k & \text{if }T>\eta.
 \end{cases}
\]
Taking expectations and using \(\eta\ind_{\{T>\eta\}}\le T\) gives
\begin{equation}\label{cost}
 \sum_{r=1}^k\prb_s(R_r)
 \le\eps+k\prb_s(T>\eta)
 \le\eps+\frac{kH_{n,A}(s)}{\eta}.
\end{equation}

\smallskip\noindent
\textit{Changing the column law.}
Fix \(r\) and write \(B=B_r\), \(B^c=[n]\setminus B\).
For \(0<v<b\) let \(\prb^{(r)}_v\) be the law under which
\(J\) is uniform on \([k]^n\) and
\[
 \prb^{(r)}_v(X=\mathbf e\mid J)
 =\prod_{i\in B}\mu_v(\mathbf e_{\cdot,i})
  \prod_{i\in B^c}\mu_s(\mathbf e_{\cdot,i})
 \qquad(\mathbf e\in E^n).
\]
For every \(v\in(0,b)\) use the sets \(D_r(J{},S)\) chosen at \(s\),
including those for \(T>\eta\).

Put \(Y=X|_{B^c}\) and write \(Y_a=X_a|_{B^c}\) for its \(a\)-th row. We have
\[
 S_i=Y_{J_{i},i}\quad(i\in B^c),\qquad S|_B=X_r|_B,\qquad
 V_a=Y|_{B_a}\quad(a\ne r).
\]
Thus \(J{},Y,X_r|_B\) determine \(S\) and hence \(D_r(J{},S)\).
They also determine \(R_r\), since membership in \(D_r(J{},S)\)
depends only on \((V_a)_{a\ne r}\).

For fixed \(r,J,Y\), let \(\chi_{r,J,Y}(x)\) be the
indicator of \(R_r\) when \(X_r|_B=x\). Every \(x\in\Omega^B\) can be completed
using diagonal columns by~\eqref{positive}. We have
\[
 \ind_{R_r}=\chi_{r,J,Y}(X_r|_B).
\]
Under either \(\prb^{(r)}_v\) or \(\prb_s\), conditionally on \(J\),
\[
 (Y,X_r|_B)\sim\mu_s^{\otimes B^c}\otimes\pi^{\otimes B}.
\]
In particular,
\[
 \prb^{(r)}_v(R_r\mid J,Y)
  =\sum_{x\in\Omega^B}\pi^{\otimes B}(x)\chi_{r,J,Y}(x)
  =\prb_s(R_r\mid J,Y).
\]
The law of \((J,Y)\) is the same under both measures.
It follows that \(\prb^{(r)}_v(R_r)=\prb_s(R_r)\).

Since \(\prb^{(r)}_v(J_{i}=r)=1/k\) and \(t\mapsto\mu_t\)
is affine, averaging over the independent labels gives, for
\(\mathbf e\in E^n\),
\[
 \prb^{(r)}_v(X=\mathbf e)
 =\prod_{i=1}^n
 \frac{(k-1)\mu_s(\mathbf e_{\cdot,i})+\mu_v(\mathbf e_{\cdot,i})}{k}
 =\mu_{a_s(v)}^{\otimes n}(\mathbf e).
\]
Thus \(\prb^{(r)}_v(W)=H_{n,A}(a_s(v))\).

\smallskip\noindent
\textit{Construction and complex extension of \(F\).}
For \(0<v<b\), set
\[
             F(v)=\sum_{r=1}^k\prb^{(r)}_v(W\cap R_r).
\]
At \(v=s\) all the laws \(\prb_s^{(r)}\) coincide with \(\prb_s\).
Since \(W\subseteq\bigcup_r R_r\),
\[
 F(s)=\sum_{r=1}^k\prb_s(W\cap R_r)\ge\prb_s(W)=H_{n,A}(s).
\]
For \(0<v<b\) we first bound each summand by the probability of \(R_r\).
Using the invariance just proved and~\eqref{cost}, we obtain
\[
 0\le F(v)\le\sum_{r=1}^k\prb^{(r)}_v(R_r)
 =\sum_{r=1}^k\prb_s(R_r)\le\eps+\frac{kH_{n,A}(s)}{\eta}.
\]
Bounding each summand instead by the probability of \(W\) gives
\[
 F(v)\le\sum_{r=1}^k\prb^{(r)}_v(W)=kH_{n,A}(a_s(v)).
\]
Together these estimates give~\eqref{small}.

To extend each summand to \(U\), fix \(r\).
For each realization of \((J,Y)\), each \(a\in[k]\) and each \(x\in\Omega^B\), let
\(f_a(x)\) be the indicator that the word equal to \(x\) on \(B\) and
to \(Y_a\) on \(B^c\) belongs to \(A\). Write \(\chi=\chi_{r,J,Y}\).
Conditionally on \(J{},Y\), the remaining columns have law
\(\mu_v^{\otimes B}\), so
\[
 \prb^{(r)}_v(W\cap R_r)
 =\Exp_{s}\left[
    \sum_{\mathbf x\in E^B}\mu_v^{\otimes B}(\mathbf x)
                 \chi(\mathbf x_r)\prod_{a=1}^k f_a(\mathbf x_a)\right].
\]
For fixed \(v\), the expression in brackets depends only on \((J,Y)\).
The law of \((J{},Y)\) does not depend on \(v\), so the right side
is a polynomial in \(v\). For complex \(v\) we use this finite sum
to define the extension of the summand. For fixed \(J{},Y\), apply
Corollary~\ref{uniform} at length \(|B|\) with \(\chi f_r\) in place of
\(f_r\). All functions take values in \(\{0,1\}\), so the inner sum
has modulus at most one on \(U\), even if \(B=\varnothing\).
Averaging and summing over \(r\) gives \(|F(v)|\le k\) on \(U\).
\end{proof}

\subsection*{Proof of Theorem~\ref{main}.}
\begin{proof}[Reductions and compactness]
Necessity was proved after~\eqref{hit}. For sufficiency, assume~\eqref{positive}.
As in Section~\ref{sec:analytic}, we may
suppose \(\sppt\pi=\Omega\) and \(\mu\ne\del\).
It suffices to treat \(k\ge3\). For \(k=2\) replace each column
\((x,y)\) by \((x,y,y)\). The new law has common marginal \(\pi\)
and diagonal masses \(\mu(x,x)\). The event is unchanged, since
\((X_1,X_2,X_2)\in A^3\Longleftrightarrow (X_1,X_2)\in A^2\). Also, \(\alpha=1\) gives probability one since
each row belongs to \(A\) almost surely.

Suppose~\eqref{hit} fails. Then \(c(\mu,\alpha)=0\) for some \(\alpha\in(0,1)\).
By the definition of the infimum, for each \(j\ge1\) we can choose
\(n_j\ge1\) and a set \(A_j\subseteq\Omega^{n_j}\) such that
\[
 \pi^{\otimes n_j}(A_j)\ge\alpha,\qquad
 H_{n_j,A_j}(1)<\frac1j.
\]
Put \(H_j=H_{n_j,A_j}\). Then \(H_j(1)\to0\) and \(|H_j|\le1\) on \(U\).
By Theorem~\ref{holomorphic}(2), after passing to a subsequence
we have \(H_j\to H\) locally uniformly on \(U\), with \(H\)
holomorphic and \(H(1)=0\). Since each \(H_j(t)\) is a probability
for \(0<t<b\), we have \(H(t)\ge0\) on this interval.

\smallskip\noindent
\textit{An isolated zero.}
To rule out \(H\equiv0\), choose \(m\) and \(\theta\) by Theorem~\ref{dhj} with \(\beta=\alpha\).
For \(i\in[n_j]\) take \(Y_i\sim\mu\) and \(L_i\) uniform on \([m]\),
all independently. Define a random map by
\[
 \Phi:[k]^m\to\Omega^{n_j},\qquad \Phi(x)_i=(Y_i)_{x_{L_i}} .
\]
For each \(x\), the coordinates of \(\Phi(x)\) are independent and each
has law \(\pi\) by the common marginal assumption.
Thus the events \(B_x=\{\Phi(x)\in A_j\}\) satisfy
\(\prb(B_x)=\pi^{\otimes n_j}(A_j)\ge\alpha\).
Theorem~\ref{dhj} gives a combinatorial line \(\mathcal L_j\subseteq[k]^m\)
with \(\prb(\bigcap_{x\in\mathcal L_j}B_x)\ge\theta\).

Write \(x^{(r)}\) for the word of a fixed line with letter \(r\)
on its nonempty set \(I\) of variable positions, and \(c_h\) for
the fixed letter at \(h\notin I\). Then
\[
  \bigl(\Phi(x^{(r)})_i\bigr)_{r=1}^k=
  \begin{cases}
    Y_i & \text{if }L_i\in I,\\
    ((Y_i)_{c_h},\ldots,(Y_i)_{c_h}) & \text{if }L_i=h\notin I.
  \end{cases}
\]
Put \(a=|I|\). For \(h\notin I\), the common letter \((Y_i)_{c_h}\)
has law \(\pi\). Since \(L_i\) is uniform and independent of \(Y_i\),
\[
 \operatorname{Law}\bigl((\Phi(x^{(r)})_i)_{r=1}^k\bigr)
 =\sum_{h\in I}\frac{\mu}{m}+\sum_{h\notin I}\frac{\del}{m}
 =\frac{a}{m}\mu+\left(1-\frac{a}{m}\right)\del=\mu_{a/m}.
\]
Independence of the pairs \((Y_i,L_i)\) now gives
\(\prb(\Phi(x^{(r)})\in A_j\ \text{for all }r\in[k])=H_j(a/m)\).
The line \(\mathcal L_j\) and the number of its variable positions
may depend on \(j\), whereas \(m\) and \(\theta\) are independent of \(j\).
Applying this calculation to \(\mathcal L_j\) and using convergence on the finite
set \(\{a/m:1\le a\le m\}\subset U\), we obtain
\[
 0<\theta\le\max_{1\le a\le m}H_j(a/m)
 \longrightarrow\max_{1\le a\le m}H(a/m).
\]
Hence \(H\not\equiv0\). Since \(H(1)=0\), Theorem~\ref{holomorphic}(3)
gives the factorization
\[
 H(w)=(w-1)^d g(w)\qquad\text{near }1,
\]
where \(d\ge1\) and \(g\) is holomorphic with \(g(1)\ne0\).
Choose a closed disc \(K=\{v:|v-1|\le\rho\}\subset U\), \(\rho>0\),
small enough that the factorization holds and \(g\) has no zeros
on a neighbourhood of \(K\), and such that
\begin{equation}\label{isolated}
 K\cap\RR\subset(0,b),\qquad \{v\in K:H(v)=0\}=\{1\}.
\end{equation}

\smallskip\noindent
\textit{Auxiliary polynomials.}
We now apply Lemma~\ref{deletions}. The first upper bound
in~\eqref{small} will force the auxiliary functions to converge to zero,
while the second will control their order of vanishing at a point
approaching \(1\).
Choose \(0<\eps_\ell\le1\) with \(\eps_\ell\downarrow0\) and let
\(\eta_\ell=\eta(k,\eps_\ell)\) be as in Theorem~\ref{rem}.
By~\eqref{isolated}, \(H\) is strictly positive on \((1-\rho,1)\)
and tends to zero as \(s\uparrow1\). We can therefore choose \(s_\ell\uparrow1\)
so that
\[
 1-\frac{\rho}{2(k-1)}<s_\ell<1,\qquad
 0<H(s_\ell)\le\eps_\ell\eta_\ell.
\]
Set \(v_\ell=k-(k-1)s_\ell\), so that
\[
 a_{s_{\ell}}(v)-1=(v-v_\ell)/k.
\]
Then \(a_{s_{\ell}}(v_\ell)=1\) and
\[
 0<v_\ell-1=(k-1)(1-s_\ell)<\rho/2,\qquad
 v_\ell\in(0,b).
\]

For each fixed \(\ell\), let \(F_{j,\ell}\) be the polynomials of
Lemma~\ref{deletions} for \(n=n_j\), \(A=A_j\), with \(\eps=\eps_\ell\) and \(s=s_\ell\).
Since \(|F_{j,\ell}|\le k\) on \(U\), Theorem~\ref{holomorphic}(2)
gives a subsequence in \(j\) converging locally uniformly on \(U\)
to a holomorphic function \(F_\ell\) with \(|F_\ell|\le k\).
This subsequence may depend on \(\ell\), since \(H_j\to H\) along
every such subsequence. For \(0<v<b\) we have \(a_{s_{\ell}}(v)\in(0,b)\).
Passing to the limit in~\eqref{small} and using
\(H(s_\ell)/\eta_\ell\le\eps_\ell\) gives
\[
 F_\ell(s_\ell)\ge H(s_\ell),\qquad
 0\le F_\ell(v)\le
 \min\left\{(k+1)\eps_\ell,\
 kH(a_{s_{\ell}}(v))\right\}
 \qquad(0<v<b).
\]

\hspace{0pt}We now let \(\ell\) tend to infinity. The first upper bound gives \(F_\ell\to0\) on \((0,b)\).
Since \(|F_\ell|\le k\) on \(U\), Theorem~\ref{holomorphic}(2) gives
a subsequence in \(\ell\) converging locally uniformly on \(U\).
Its holomorphic limit vanishes on \((0,b)\), hence on all of \(U\)
by connectedness and Theorem~\ref{holomorphic}(3).
We restrict \(\ell\) to this subsequence.

\smallskip\noindent
\textit{The order of vanishing.}
The second upper bound, evaluated at \(v_\ell\), gives
\[
 0\le F_\ell(v_\ell)\le kH(1)=0.
\]
For real \(v\ne v_\ell\) sufficiently close to \(v_\ell\),
we therefore have
\[
 0\le F_\ell(v)\le kH(a_{s_{\ell}}(v))
 =k^{1-d}|v-v_\ell|^{d}|g(a_{s_{\ell}}(v))|=O(|v-v_\ell|^d).
\]
Thus \(F_\ell\) vanishes to order at least \(d\) at \(v_\ell\).
Indeed, \(F_\ell(s_\ell)\ge H(s_\ell)>0\), so \(F_\ell\) is not
identically zero. If its order of vanishing at \(v_\ell\) were \(h<d\),
Theorem~\ref{holomorphic}(3) would give
\[
 F_\ell(v)=(v-v_\ell)^hG_\ell(v) \qquad\text{near }v_\ell,
\]
with \(G_\ell\) holomorphic and \(G_\ell(v_\ell)\ne0\). Along the real
axis we would then have
\[
 |G_\ell(v)|=O(|v-v_\ell|^{d-h})\longrightarrow0
 \qquad(v\to v_\ell),
\]
contrary to the continuity of \(G_\ell\).

\smallskip\noindent
\textit{The final contradiction.}
We normalize the quotient so that its value at \(s_\ell\) is
\(F_\ell(s_\ell)/H(s_\ell)\). As \(s_\ell-v_\ell=k(s_\ell-1)\),
we have
\[
 (s_\ell-v_\ell)^dg(s_\ell)=k^d(s_\ell-1)^dg(s_\ell)=k^dH(s_\ell).
\]
Since \(H(s_\ell)>0\), we have \(g(s_\ell)\ne0\).
By the order of vanishing just proved, the function
\[
 Q_\ell(v)=\frac{k^d F_\ell(v)}{(v-v_\ell)^d g(s_\ell)}
\]
extends holomorphically to \(U\). At \(s_\ell\) we obtain
\[
 Q_\ell(s_\ell){}=\frac{k^d F_\ell(s_\ell)}{(s_\ell-v_\ell)^dg(s_\ell)}
 =\frac{F_\ell(s_\ell)}{H(s_\ell)}\ge1.
\]
For \(v\in\partial K\) we have \(|v-v_\ell|\ge |v-1|-|v_\ell-1|\ge\rho/2\).
Since \(s_\ell\in K\), Theorem~\ref{holomorphic}(1) gives
\[
 1\le Q_\ell(s_\ell)\le\max_{v\in\partial K}|Q_\ell(v)|
 \le\left(\frac{2k}{\rho}\right)^d
 \frac{\max_{v\in\partial K}|F_\ell(v)|}{|g(s_\ell)|}
 \longrightarrow0
\]
since \(F_\ell\to0\) uniformly on \(\partial K\) and
\(g(s_\ell)\to g(1)\ne0\). This contradiction completes the proof.
\end{proof}

\vspace{0pt}
\subsection*{Independent columns with different laws}
\Haz{}, Holenstein and Mossel~\cite[Theorem~3.2 and \S3.4.1]{HHM}
allow the column laws to vary under a uniform positive lower bound on
the diagonal masses and a uniform upper bound strictly below one on
the maximal correlation between any one entry and the remaining entries
in its column. The following corollary removes the correlation
assumption. The lower bound on the diagonal masses is imposed on the
support of each marginal \(\pi_j\).

\begin{corollary}\label{varying}
Let \(k\ge2\) and \(0<\alpha,\delta\le1\). There is a constant
\(C=C(k,\alpha,\delta)>0\) with the following property.
Let \(X_1,\ldots,X_k\) be the rows of an array of \(n\ge1\) independent
columns with entries in a finite set \(\Omega\). Suppose that the law
\(\mu^{(j)}\) of column \(j\) has common marginal \(\pi_j\) and satisfies
\[
 \mu^{(j)}(x,\ldots,x)\ge\delta
 \qquad(j\in[n],\ x\in\sppt\pi_j).
\]
Then for every \(A\subseteq\Omega^n\),
\[
 (\pi_1\otimes\cdots\otimes\pi_n)(A)\ge\alpha
 \quad\Longrightarrow\quad
 \prb(X_1\in A,\ldots,X_k\in A)\ge C.
\]
\end{corollary}
\begin{proof}
Put \(d=\lfloor1/\delta\rfloor\). Summing the diagonal masses gives
\(|\sppt\pi_j|\le d\) for every \(j\). Restricting \(A\) to
\(\prod_j\sppt\pi_j\) and relabelling the letters separately in each
column, we may take \(\Omega=[d]\).

For each nonempty \(S\subseteq[d]\), the laws on \(S^k\) with equal
marginals and all diagonal masses at least \(\delta\) form a polytope.
List the vertices of all these polytopes as \(\nu_1,\ldots,\nu_m\),
extending each law by zero to \([d]^k\). Write \(\tau_i\) for the common
marginal of \(\nu_i\). With \(\Lambda=[d]^m\) and
\(z_r=(z_{r,i})_{i=1}^m\in\Lambda\) for \(r\in[k]\), define the product law
\(\nu_\ast=\bigotimes_{i=1}^m\nu_i\) on \(\Lambda^k\) by
\[
 \nu_\ast(z_1,\ldots,z_k)=\prod_{i=1}^m\nu_i(z_{1,i},\ldots,z_{k,i}).
\]
Its common marginal is \(\tau=\bigotimes_{i=1}^m\tau_i\), and
\(\nu_\ast(z,\ldots,z)\ge\delta^m\) for every \(z\in\sppt\tau\).
Thus Theorem~\ref{main} gives \(c(\nu_\ast,\alpha/2)>0\).

We adapt the conditioning argument in the proof of~\cite[Lemma~6.4]{HHM}.
Write \(\mu^{(j)}=\sum_{i=1}^m t_{j,i}\nu_i\) as a convex combination.
Let \(Y_1,\ldots,Y_k\) be the rows of an array of \(n\) independent
columns of law \(\nu_\ast\). Independently of this array choose independent indices
\(I=(I_1,\ldots,I_n)\) with \(\prb(I_j=i)=t_{j,i}\).
For \(u\in[m]^n\) put
\[
 P_u:\Lambda^n\to[d]^n,\qquad
 (P_u(y))_j=(y_j)_{u_j},\qquad B_u=P_u^{-1}(A).
\]
Since all \(k\) rows use the same \(I_j\), column \(j\) of the projected
array has law \(\sum_i t_{j,i}\nu_i=\mu^{(j)}\). The columns remain independent,
so \((P_I(Y_r))_{r=1}^k\) has the law of \((X_r)_{r=1}^k\).
For \(\beta_u=\tau^{\otimes n}(B_u)\) we have
\[
 \Exp\beta_I=\prb(P_I(Y_1)\in A)
 =(\pi_1\otimes\cdots\otimes\pi_n)(A)\ge\alpha.
\]
Since \(\beta_I\le1\), it follows that
\(\prb(\beta_I\ge\alpha/2)\ge\alpha/(2-\alpha)\).
Conditioning on \(I\) and applying~\eqref{hit} to \(B_I\) on this event gives
\[
 \prb(X_1\in A,\ldots,X_k\in A)
 =\prb(Y_1\in B_I,\ldots,Y_k\in B_I)
 \ge\frac{\alpha}{2-\alpha}\,c(\nu_\ast,\alpha/2).
\]
The law \(\nu_\ast\) depends only on \(k\) and \(\delta\).
\end{proof}
\vspace{0pt}

\enlargethispage*{13pt}
\subsection*{Arithmetic progressions and affine lines.}
\begin{proof}[Proof of Corollary~\ref{count}]
For \(|G|=1\) the probability is one. Suppose \(|G|\ge2\).
For each \(g\in G\) and each value of \(D\), the map \(Y\mapsto g^DY\)
permutes \(G^n\). Thus the rows \(g^DY\) are uniform on \(G^n\).
Since the pairs \((Y_i,D_i)\) are independent and identically distributed,
so are the columns \((g^{D_i}Y_i)_{g\in G}\). Their common law
\(\mu\) on \(G^{|G|}\) satisfies
\[
 \mu(x,\ldots,x)\ge\prb(Y_i=x,D_i=0)=\frac{1-t}{|G|}>0
 \qquad(x\in G).
\]
By Theorem~\ref{main} we may take \(b(G,t,\alpha)=c(\mu,\alpha)\).

For \(G=\ZZ/m\ZZ\) and \(t=1/2\), the rows
are \(Y+jD\), \(0\le j<m\), and every pair \((Y,D)\) has mass
\((2m)^{-n}\). If \(D_i=1\) for some \(i\), the \(i\)-th coordinates
of \(Y+jD\), \(0\le j<m\), are pairwise distinct.
Since \(\prb(D=0)=2^{-n}\), the count is at least
\[
 (b(G,1/2,\alpha)-2^{-n})(2m)^n
 \ge \tfrac12 b(G,1/2,\alpha)(2m)^n
\]
once \(2^{-n}\le b(G,1/2,\alpha)/2\).
\end{proof}
\filbreak
\begin{proof}[Proof of Corollary~\ref{field}]
Put \(s=|S|\), \(G=(\FF_q,+)\) and \(t=1-1/s\).
With \(b(G,t,\alpha)\) as in Corollary~\ref{count}, set
\[
 c_0:=\frac12 b(G,t,\alpha)>0 .
\]
Choose \(n_0\ge1\) with \(s^{-n_0}\le c_0\). For \(n\ge n_0\)
take \(Y,D\) as in Corollary~\ref{count} and let \(R=(R_1,\ldots,R_n)\)
be uniform on \((S\setminus\{0\})^n\), independently of \(Y,D\).
Define the linear bijection \(T_R:\FF_q^n\to\FF_q^n\) by
\(T_R(x)=(R_ix_i)_{i=1}^n\) and put \(\mathbf U=T_R(Y)\) and
\(\mathbf V=T_R(D)\).

Since \(|T_R^{-1}(A)|=|A|\) and \(T_R(Y+aD)=\mathbf U+a\mathbf V\)
for every \(a\in\FF_q\), applying the first part of Corollary~\ref{count}
to \(T_R^{-1}(A)\) conditionally on \(R\) gives
\[
 \prb(\mathbf U+\FF_q\mathbf V\subseteq A\mid R)\ge b(G,t,\alpha)=2c_0.
\]
The coordinates of \(\mathbf V\) are independent and satisfy
\[
 \prb(R_iD_i=0)=1-t=\frac1s,\qquad
 \prb(R_iD_i=a)=\frac{t}{s-1}=\frac1s
 \quad(a\in S\setminus\{0\}).
\]
Thus \(\mathbf V\) is uniform on \(S^n\). Given \(R,D\), the vector
\(\mathbf U\) is uniform on \(\FF_q^n\), so \((\mathbf U,\mathbf V)\)
is uniform on \(\FF_q^n\times S^n\).
Averaging over \(R\) gives \(\prb(\mathbf U+\FF_q\mathbf V\subseteq A)\ge 2c_0\).
Subtracting the \(|A|\) pairs with \(\mathbf V=0\) gives
\[
 \begin{aligned}
 \#\{(x,d)\in\FF_q^n\times(S^n\setminus\{0\}):x+\FF_q d\subseteq A\}
 &= (qs)^n\prb(\mathbf U+\FF_q\mathbf V\subseteq A)-|A|\\
 &\ge (qs)^n(2c_0-s^{-n})\ge c_0(qs)^n .
 \end{aligned}
\]
\end{proof}

\section{Gaussian columns}\label{sec:gaussian}

We turn to the Gaussian analogue of Theorem~\ref{main}.
Throughout this section Gaussian vectors are allowed
to have singular covariance matrices. For centred real random
vectors \(U,V\) with finite second moments we write
\(\Cov(U,V)=\Exp[UV^{\mathsf T}]\) and \(\Cov(U)=\Cov(U,U)\).

For \(k\ge2\) and \(d\ge1\), let \(Y=(Y_1,\ldots,Y_k)\) be a centred Gaussian column with entries
in \(\RR^d\) and common marginal \(\gamma\). Let
\(Z_1,\ldots,Z_k\) be the rows of an array of \(n\) independent
copies of \(Y\). For \(0<\alpha\le1\), as in~\eqref{hit}, put
\[
 c_Y(\alpha)=\inf_{n\ge1}\ \inf_{\substack{A\subseteq(\RR^d)^n\ {\rm Borel}\\
                    \gamma^{\otimes n}(A)\ge\alpha}}
         \prb(Z_1\in A,\ldots,Z_k\in A).
\]
We call \(Y\) \emph{same-set hitting} if \(c_Y(\alpha)>0\) for every
\(\alpha\in(0,1]\).

We recall the facts about probability measures on Euclidean spaces
used below. For regularity, weak convergence and Gaussian vectors
see~\cite[Lemma~1.34, Theorem~4.25 and Lemma~13.1]{Kallenberg}.
For the central limit theorem in part~(4) see~\cite[Theorem~3.10.7]{Durrett}.

\begin{theorem}\label{probability}
\leavevmode
\begin{enumerate}
\item For any Borel probability measure \(\lambda\) on \(\RR^a\)
and Borel set \(A\),
\[
 \lambda(A)=\sup\{\lambda(K): K\subseteq A,\ K\text{ closed}\}.
\]
\item If \(T_L\xrightarrow{\mathrm{law}}T\) in \(\RR^a\), then for
every open \(U\subseteq\RR^a\) and closed \(F\subseteq\RR^a\),
\[
 \liminf_{L\to\infty}\prb(T_L\in U)\ge\prb(T\in U),\qquad
 \limsup_{L\to\infty}\prb(T_L\in F)\le\prb(T\in F).
\]
\item A centred Gaussian vector \(T\) has law \(N(0,\Cov(T))\).
For any decomposition \(T=(T_1,\ldots,T_m)\) into blocks,
\[
 \Cov(T_i,T_j)=0\quad(i\ne j)
 \quad\Longrightarrow\quad
 \operatorname{Law}(T)=\bigotimes_{i=1}^m\operatorname{Law}(T_i).
\]
\item If \(V_1,V_2,\ldots\) are independent copies of a centred vector
in \(\RR^a\) with finite second moment and covariance \(M\), then
\[
 L^{-1/2}\sum_{j=1}^L V_j\xrightarrow{\mathrm{law}}N(0,M).
\]
\end{enumerate}
\end{theorem}

We now transfer the lower bound in Theorem~\ref{main} to Gaussian
columns, retaining the same constant \(c(\mu,\alpha)\).

\begin{corollary}\label{transfer}
Let \((S_1,\ldots,S_k)\sim\mu\) have common marginal \(\pi\) on
a finite set \(\Omega\), with \(\mu(x,\ldots,x)>0\) for all
\(x\in\sppt\pi\). Let \(f:\Omega\to\RR^d\) satisfy
\(\Exp_\pi f=0\). If
\[
 \Cov(Y_r,Y_s)=\Sigma_{rs}:=\Exp[f(S_r)f(S_s)^{\mathsf T}]
             \qquad(r,s\in[k]),
\]
then \(c_Y(\alpha)\ge c(\mu,\alpha)>0\) for every \(0<\alpha\le1\).
\end{corollary}

\begin{proof}
Fix \(n\) and a Borel set \(A\) with \(\gamma^{\otimes n}(A)\ge\alpha\).
If \(\pi\) is a point mass, then \(Y=0\) almost surely and the
probability is one. Otherwise put \(p=\max_{x\in\Omega}\pi(x)<1\).
For \(L\ge1\) take \(nL\) independent columns of law \(\mu\) with
rows \(X_1,\ldots,X_k\). For \(x\in\Omega^{nL}\) put
\[
 \Phi_L(x)=\left(L^{-1/2}\sum_{j=1}^L f(x_{(i-1)L+j})\right)_{i=1}^n,
 \qquad Z_{r,L}=\Phi_L(X_r)\quad(r\in[k]).
\]
For \(1\le j\le L\) form the vector \(V_j\) with blocks
\(V_{j,i,r}=f(X_{r,(i-1)L+j})\), ordered first by \(i\) and then
by \(r\). Distinct \(j\) use disjoint sets of columns, so the \(V_j\)
are independent and identically distributed. For fixed \(n\), their
common law is that of \(n\) independent copies of
\((f(S_1),\ldots,f(S_k))\), regardless of \(L\). They are centred
and bounded, and independence of distinct columns gives
\[
 \Cov(V_{j,i,r},V_{j,i',s})=\ind_{\{i=i'\}}\Sigma_{rs}.
\]
By Theorem~\ref{probability}(3)--(4) the limit of
\(L^{-1/2}\sum_j V_j\) consists of \(n\) independent copies of \(Y\).
Ordering the entries by rows gives
\[
  (Z_{1,L},\ldots,Z_{k,L})\xrightarrow{\mathrm{law}}(Z_1,\ldots,Z_k).
\]

The boundary of \(A\) may have positive measure. We first approximate
\(A\) from within and then enlarge the finite inverse image to retain
the threshold \(\alpha\). For \(0<\eps<\alpha\), choose a closed set
\(K\subseteq A\) with \(\gamma^{\otimes n}(K)>\alpha-\eps\)
by Theorem~\ref{probability}(1). For \(h>0\) let
\(U_h=\{z\in(\RR^d)^n:\operatorname{dist}(z,K)<h\}\) and put
\(B_L=\Phi_L^{-1}(U_h)\). Since projection onto the first row is
continuous, Theorem~\ref{probability}(2) gives
\[
 \liminf_{L\to\infty}\pi^{\otimes nL}(B_L)
 \ge\gamma^{\otimes n}(U_h)>\alpha-\eps.
\]
For all sufficiently large \(L\), \(\pi^{\otimes nL}(B_L)>\alpha-\eps\).
Choose \(C_L\supseteq B_L\) of minimum cardinality subject to
\(\pi^{\otimes nL}(C_L)\ge\alpha\). If \(x\in C_L\setminus B_L\), then
\[
 \pi^{\otimes nL}(C_L)
 =\pi^{\otimes nL}(C_L\setminus\{x\})+\pi^{\otimes nL}(\{x\})
 <\alpha+p^{nL}.
\]
Thus \(\pi^{\otimes nL}(C_L\setminus B_L)\le\eps+p^{nL}\),
also when \(C_L=B_L\).
Theorem~\ref{main} gives \(c(\mu,\alpha)>0\). By~\eqref{hit},
the definition of \(B_L\) and the union bound, we obtain
\[
 c(\mu,\alpha)
 \le\prb(X_1\in C_L,\ldots,X_k\in C_L)
 \le\prb\bigl((Z_{r,L})_{r=1}^k\in(\overline{U_h})^k\bigr)
       +k(\eps+p^{nL}).
\]
Take the upper limit in \(L\) and apply Theorem~\ref{probability}(2)
to the closed set \((\overline{U_h})^k\). Since \(p<1\), this gives
\[
 c(\mu,\alpha)\le\prb\bigl((Z_r)_{r=1}^k\in(\overline{U_h})^k\bigr)+k\eps .
\]
As \(h\downarrow0\) the closed sets decrease to \(K^k\subseteq A^k\).
By continuity from above,
\[
 c(\mu,\alpha)\le\prb\bigl((Z_r)_{r=1}^k\in K^k\bigr)+k\eps
               \le\prb\bigl((Z_r)_{r=1}^k\in A^k\bigr)+k\eps .
\]
Letting \(\eps\downarrow0\) proves the assertion.
\end{proof}

Under transitive permutation symmetry, we can use Corollary~\ref{transfer}
to characterize same-set hitting for Gaussian columns.

\begin{theorem}\label{transitive}
Let \(Y=(Y_1,\ldots,Y_k)\) be a centred Gaussian column in
\((\RR^d)^k\). Suppose a group \(\Gamma\) of permutations of \([k]\)
acts transitively on \([k]\) and
\[
 (Y_{\sigma(1)},\ldots,Y_{\sigma(k)})\ \stackrel{\rm law}{=}\ Y
 \qquad(\sigma\in\Gamma).
\]
Put \(\bar Y=k^{-1}\sum_{r=1}^kY_r\),
\(D=\Cov(Y_1)\) and \(V=\Cov(\bar Y)\). Then
\[
 c_Y(\alpha)>0\ \text{for every }0<\alpha\le1
 \quad\Longleftrightarrow\quad \ker V=\ker D.
\]
\end{theorem}

\begin{proof}
\hspace{0pt}\textit{Necessity.}
By transitivity all entries have the same law. If \(u\in\ker D\),
then \(u^{\mathsf T}Y_r=0\) almost surely for each \(r\), so
\(u\in\ker V\). If \(u\in\ker V\setminus\ker D\), then
\[
 u^{\mathsf T}Y_1\sim N(0,u^{\mathsf T}Du),\qquad u^{\mathsf T}Du>0,
 \qquad \sum_{r=1}^k u^{\mathsf T}Y_r=k u^{\mathsf T}\bar Y=0
 \quad\text{almost surely}.
\]
Thus for the half-space \(A=\{y:u^{\mathsf T}y>0\}\) we have
\(\gamma(A)=1/2\) and
\[
 0\le c_Y(1/2)\le\prb(Y_1\in A,\ldots,Y_k\in A)
 \le\prb\left(\sum_{r=1}^k u^{\mathsf T}Y_r>0\right)=0.
\]

\smallskip\noindent
\textit{Sufficiency.}
Suppose that \(\ker V=\ker D\). We construct a finite law with covariance
\(\Sigma=\Cov(Y)\) to which Corollary~\ref{transfer} applies.
If \(D=0\) the assertion holds
since \(Y=0\) almost surely. Otherwise \(V\) and \(D\) are positive
definite on \((\ker D)^\perp\). Choose
\[
 0<\delta<\min\left\{1,\,
 \min_{\substack{u\perp\ker D\\\|u\|=1}}
          \frac{u^{\mathsf T}Vu}{u^{\mathsf T}Du}\right\}.
\]
The inner minimum is positive by compactness. Both matrices vanish
on \(\ker D\), so \(V-\delta D\) is positive semidefinite.

Let \(J\) be the \(k\times k\) matrix of ones.
A column \((X,\ldots,X)\) with \(\Cov(X)=D\) has covariance
\(J\otimes D\). To give such a component weight \(\delta\) in our
mixture, we first show that \(\Sigma-\delta J\otimes D\) is positive
semidefinite.
Since \(\bar Y\) is unchanged by permutations, transitivity gives
\[
 \Cov(Y_r,\bar Y)=\frac1k\sum_{s=1}^k\Cov(Y_s,\bar Y)=V
 \qquad(r\in[k]).
\]
Since \(V\) is symmetric, \(\Cov(\bar Y,Y_s)=V\) as well.
Writing \(\Sigma_{rs}=\Cov(Y_r,Y_s)\), we obtain
\[
 \Cov(Y_r-\bar Y,Y_s-\bar Y)=\Sigma_{rs}-V-V+V=\Sigma_{rs}-V .
\]
Consequently the matrix
\[
 R=\frac{\Sigma-\delta J\otimes D}{1-\delta}
  =\frac{\Cov\bigl((Y_r-\bar Y)_{r=1}^k\bigr)+J\otimes(V-\delta D)}
         {1-\delta}
\]
is positive semidefinite. Indeed, the quadratic form of the second
summand in the numerator at \((u_r)_{r=1}^k\) is
\((\sum_r u_r)^{\mathsf T}(V-\delta D)(\sum_r u_r)\).
The diagonal blocks of \(R\) equal \(D\), and its blocks satisfy
\(R_{\sigma(r),\sigma(s)}=R_{rs}\) for every \(\sigma\in\Gamma\).

Let \(B=R^{1/2}\) be the positive semidefinite square root of \(R\), and let
\(\xi\) have \(kd\) independent entries uniform on \(\{-1,1\}\).
The vector \(W=(W_1,\ldots,W_k)=B\xi\), with blocks of size \(d\),
has finite support, mean zero and covariance \(BB^{\mathsf T}=R\).
For \(\sigma\in\Gamma\) let \(P_\sigma\) be the block permutation matrix
defined by \((P_\sigma x)_r=x_{\sigma(r)}\).
Since \(P_\sigma R P_\sigma^{\mathsf T}=R\), uniqueness of the positive
semidefinite square root gives \(P_\sigma B P_\sigma^{\mathsf T}=B\).
Thus
\[
 P_\sigma W=B P_\sigma\xi\ \stackrel{\rm law}{=}\ B\xi=W.
\]
By transitivity all \(W_r\) have the same law \(\pi\), centred with
covariance \(D\).

Put \(\Omega=\sppt\pi\) and define a law on \(\Omega^k\) by
\[
 \mu=(1-\delta)\operatorname{Law}(W_1,\ldots,W_k)
            +\delta\operatorname{Law}(W_1,\ldots,W_1).
\]
It has marginal \(\pi\) in every position and
\(\mu(x,\ldots,x)\ge\delta\pi(x)>0\) for all \(x\in\Omega\).
Since both laws in the mixture are centred, its covariance is
\[
             (1-\delta)R+\delta J\otimes D=\Sigma.
\]
Corollary~\ref{transfer} with \(f(x)=x\) gives
\(c_Y(\alpha)\ge c(\mu,\alpha)>0\).
\end{proof}

For real scalar entries of variance one, let \(\Sigma=\Cov(Y)\). The condition in
Theorem~\ref{transitive} is
\(\ker\Sigma\subseteq\mathbf1^\perp\), where
\(\mathbf1=(1,\ldots,1)^{\mathsf T}\). Indeed, transitivity makes
the row sums equal, so
\(\Sigma\mathbf1=k\operatorname{Var}(\bar Y)\mathbf1\).
If \(\operatorname{Var}(\bar Y)>0\), then
\(\mathbf1\in\operatorname{im}\Sigma=(\ker\Sigma)^\perp\).
Otherwise \(\mathbf1\in\ker\Sigma\).
This gives the real scalar version of the criterion suggested in~\cite[Remark~6.2]{Three}
under the transitivity assumption. For fixed \(\Sigma\),
Koide~\cite[Theorem~23.1 and (23.1)]{Koide} obtains the same scalar
criterion \(\mathbf1\in\operatorname{im}\Sigma\) without transitivity
for sequences of functions satisfying a uniform polynomial
approximation condition in \(L^2\).

We apply Theorem~\ref{transitive} to a family of complex Gaussian
columns. A complex Gaussian vector
has jointly Gaussian real and imaginary parts. We write
\(\gamma_{2n}\) for the standard complex
Gaussian law on \(\CC^{2n}\), with independent real and imaginary
parts of variance \(1/2\) in each of the \(2n\) independent coordinates.

\begin{corollary}\label{gaussmt}
Let \(m\ge3\) be an integer, \(0<t<1\), \(\zeta=\exp(2\pi\mathrm i/m)\), and let
\[
 G=\bigl(G_0^-,\ldots,G_{m-1}^-,G_0^+,\ldots,G_{m-1}^+\bigr)^{\mathsf T}
\]
be a centred complex Gaussian vector with
\[
 \Exp[GG^{\mathsf T}]=0,\qquad
 \Exp[GG^*]=\begin{pmatrix}Q&0\\0&\overline Q\end{pmatrix},
 \qquad Q_{rs}=1-t+t\zeta^{s-r}\quad(0\le r,s<m).
\]
Take \(n\) independent copies of \(G\) and write \(G_r^\pm(n)\)
for the vector of their \(G_r^\pm\) coordinates.
For every \(0<\alpha\le1\) there is a constant \(c_{m,t,\alpha}>0\)
such that for all \(n\ge1\) and all Borel sets \(A\subseteq\CC^{2n}\),
\[
 \gamma_{2n}(A)\ge\alpha
 \quad\Longrightarrow\quad
 \prb\bigl((G_r^-(n),G_r^+(n))\in A\ \text{for all }0\le r<m\bigr)
 \ge c_{m,t,\alpha}.
\]
\end{corollary}
\begin{proof}
For \(v=(1,\zeta^{-1},\ldots,\zeta^{-(m-1)})^{\mathsf T}\) and
\(\mathbf1\in\RR^m\) the
vector of ones, \(Q=(1-t)\mathbf1\mathbf1^*+tvv^*\) is positive
semidefinite. To apply Theorem~\ref{transitive} with \(k=m\), we
identify each \(Y_{r+1}=(G_r^-,G_r^+)\) with
\((\Re G_r^-,\Im G_r^-,\Re G_r^+,\Im G_r^+)\in\RR^4\).
Write \(G=X+\mathrm i W\) with \(X,W\) real and \(C=\Exp[GG^*]\).
The identity \(\Exp[GG^{\mathsf T}]=0\) gives
\[
 \Exp[XX^{\mathsf T}]=\Exp[WW^{\mathsf T}],\qquad
 \Exp[XW^{\mathsf T}]=-\Exp[WX^{\mathsf T}].
\]
Since \(C=\Exp[XX^{\mathsf T}+WW^{\mathsf T}]
+\mathrm i\Exp[WX^{\mathsf T}-XW^{\mathsf T}]\), we obtain
\[
 \Cov\begin{pmatrix}X\\ W\end{pmatrix}
 =\frac12\begin{pmatrix}\Re C&-\Im C\\ \Im C&\Re C\end{pmatrix}.
\]
Thus \(Q_{rr}=1\) and the zero off-diagonal blocks of \(C\)
give \(D=\Cov(Y_{r+1})=I_4/2\). Simultaneous cyclic shifts of the
indices preserve \(C\), hence the real covariance and the joint law
by Theorem~\ref{probability}(3). These shifts act transitively.
For \(\bar Y=m^{-1}\sum_{r=0}^{m-1}Y_{r+1}\), the first two coordinates
have zero cross-covariance with the last two. Since \(\sum_{r=0}^{m-1}\zeta^r=0\),
\[
 \frac1{m^2}\sum_{r,s=0}^{m-1}Q_{rs}
 =1-t+\frac{t}{m^2}\left|\sum_{r=0}^{m-1}\zeta^r\right|^2=1-t,
 \qquad V=\Cov(\bar Y)=\frac{1-t}{2}I_4.
\]
Both kernels in Theorem~\ref{transitive} are therefore zero.
The coordinate permutation
\[
 \bigl((z_i^-,z_i^+)\bigr)_{i=1}^n
 \longmapsto\bigl((z_i^-)_{i=1}^n,(z_i^+)_{i=1}^n\bigr)
\]
sends \(N(0,D)^{\otimes n}\) to \(\gamma_{2n}\). Applying
Theorem~\ref{transitive} to the inverse image of \(A\) under this
permutation gives the assertion with \(c_{m,t,\alpha}=c_Y(\alpha)\).
\end{proof}

\enlargethispage*{9pt}
For \(m=3\) and \(t=1/2\), the two diagonal blocks are precisely those
in~\cite[(18)]{Three}, with the convention of~\cite[\S5.1.3]{Three}.
The character formula preceding that display gives
\(\operatorname{diag}(\overline Q,Q)\). Swapping the second and third
positions in both blocks gives \(\operatorname{diag}(Q,\overline Q)\)
without changing the event.
In the order of the six coordinates of \(G\) the three pairs are
\((1,4),(2,5),(3,6)\). This gives the bound in
\cite[Conjecture~6.1]{Three}, proved by Manuja~\cite{Manuja}.

\section*{Acknowledgements}
The author acknowledges INdAM--GNSAGA. This work was supported by
Marco Dalai's ERC Advanced Grant ZENIT (Near-Zero-Error Information
Theory, Horizon Europe grant agreement No.~101264200).\footnote{Funded by the European Union. Views and opinions expressed are however
those of the author only and do not necessarily reflect those of the
European Union or the European Research Council Executive Agency.
Neither the European Union nor the granting authority can be held
responsible for them.}

\enlargethispage*{28pt}

The author set the direction and scope of the research and used
ChatGPT (including GPT-6.2 Sol and GPT-6.3 Astra) to develop the
mathematical arguments and refine the exposition through successive
rounds of discussion and revision. ChatGPT also generated preliminary
drafts of the proofs and assisted with the literature review.
Claude Opus 5.5 and 5.6 were used to review successive drafts and
suggest revisions. The author independently verified all mathematical
arguments, revised the manuscript and takes full responsibility for
its contents.

\end{document}